\documentclass{amsart}

\usepackage{hyperref}
\usepackage{bbm}
\usepackage{stmaryrd}
\usepackage{mathrsfs}

\usepackage{amssymb}
\usepackage{tikz}
\usetikzlibrary{cd}
\usetikzlibrary{matrix,arrows}

\makeatletter

\newfont{\gothic}{eufm10 scaled 1100}

\theoremstyle{plain}    
\newtheorem*{thm*}{Theorem}
\newtheorem{thm}{Theorem}[section]
\numberwithin{equation}{section} 
\numberwithin{figure}{section} 
\theoremstyle{plain}    
\theoremstyle{plain}    
\theoremstyle{plain}    
\theoremstyle{plain}
\newtheorem{lem}[thm]{Lemma} 
\theoremstyle{plain}    
\newtheorem{prop}[thm]{Proposition} 
\theoremstyle{plain}    
\theoremstyle{remark}
\newtheorem{rem}[thm]{Remark}
\theoremstyle{remark}    

\theoremstyle{remark}

\usepackage[style=alphabetic]{biblatex}

\usepackage{graphicx}

\usepackage[most]{tcolorbox} 
\usepackage{xcolor} 

\newtcblisting{leancode}{
 listing only, 
 colback=black!5, 
 colframe=black!15,
 boxrule=0pt,
 arc=2pt, 
 left=2mm, 
 right=2mm, 
 top=1mm, 
 bottom=1mm, 
 listing only, 
 breakable,
 fontupper=\tiny\ttfamily, }

\newcommand{\lean}[1]{%
\tcbox[ 
 on line,
 boxrule=0pt,
 colback=black!8, 
 arc=2pt,
 boxsep=1pt,
 left=1pt,
 right=1pt,
 top=0pt, 
 bottom=0pt,
 fontupper=\small\ttfamily, 
]{\texttt{\detokenize{#1}}}
}

\makeatother

\begin{document}

\title{Nagata's Conjecture: Proof and Lean Formalization by Open AI}


\author{Thomas Eckl}

\keywords{Nagata's Conjecture, Open AI, Lean formalization}

\subjclass{14C20, 14J26}


\address{Thomas Eckl, Department of Mathematical Sciences, The University of Liverpool, Mathematical
               Sciences Building, Liverpool, L69 7ZL, England, U.K.}

\email{thomas.eckl@liv.ac.uk}

\urladdr{http://pcwww.liv.ac.uk/~eckl/}

\maketitle

\begin{abstract}
We present a self-contained proof of Nagata's Conjecture, following as closely as possible the manuscript posted by Open AI and discussing alongside the changes necessary to turn it into a submission that can be accepted for publication in a journal. Furthermore, we inspect the accompanying Lean formalization also provided by Open AI and verify that the formalized statement actually corresponds to Nagata's Conjecture. We determine how closely the formalized proof follows the arguments in the natural language proof and comment on the quality of the code and what changes are needed to make it suitable for further use by mathematicians and AI tools. 
\end{abstract}


\pagestyle{myheadings}
\markboth{THOMAS ECKL}{NAGATA'S CONJECTURE: OPEN AI'S PROOF AND FORMALIZATION}

\setcounter{section}{-1}

\section{Introduction}

In 1959 Masayoshi Nagata published a solution to Hilbert's 14th problem, disproving the finite generatedness of certain rings of invariants \cite{Nag59}. On the way, he stated the following conjecture:

\begin{thm*}[conjectured by Nagata, proven in \cite{OpenAI2026Nagata}]
For $r \geq 10$ very general distinct points $p_1, \ldots, p_r$ in the complex projective plane $\mathbb{P}^2_\mathbb{C}$ every plane algebraic curve $C \subseteq \mathbb{P}^2_\mathbb{C}$ of degree $d$ and multiplicity $m_i := \mathrm{mult}_{p_i} C$ in point $p_i$, $i = 1, \ldots, r$, satisfies
\[ d \sqrt{r} > \sum_{i=1}^r m_i. \]
\end{thm*}

He proved it immediately for square numbers $r = k^2 \geq 10$, sufficient for his purposes, but explicitly asked it for all $r \geq 10$. Note that in subsequent reformulations of Nagata's Conjecture the strict inequality was replaced by $\geq$ (see e.g. \cite[Rem.5.1.14]{LazPAG1}. Nagata, however, showed it with $>$ already in the square case, and this proof is less straight-forward than showing that $H - \sqrt{\frac{1}{r}} \sum_i E_i$ is a nef divisor on the blow up of $\mathbb{P}^2_\mathbb{C}$ in the points $p_1, \ldots, p_n$ (see Sec.~\ref{square-ssec}). A more complete history of the approaches to the Conjecture, with further context and motivation, can be found in \cite{Tev26, Bru26}.

On October 6th, 2026, Open AI released a manuscript, one of many, claiming to present a proof of Nagata's Conjecture and dated on September 23, 2026 \cite{OpenAI2026Nagata}. It was accompanied by a Lean repository asserting to contain a formalization of both Conjecture and proof. In the following weeks, Jenia Tevelev \cite{Tev26} posted an account of the proof on the arXiv, and Juliette Bruce \cite{Bru26} explored its strategy on a closely related conjecture, the Nagata-Biran-Szemberg Conjecture. Neither of them discussed the Lean formalization. 

In this paper, we will pursue objectives different to those in the works of Tevelev and Bruce:
\begin{itemize}
\item How close is the Open AI manuscript to an article of a standard that makes it acceptable for a serious mathematical journal? What changes need to be made? To this purpose we produce a write-up of our own as close as possible to the proposed proof, thus also verifying its correctness. 
\item A formalization of a theorem and its proof can only be trusted if the formalised statement corresponds to the natural language theorem. Verifying this is a non-trivial task, especially if the code is of poor standard, and we discuss it for the Lean repository provided by Open AI.
\item We also investigate how close the formalised proof follows the natural language proof in the manuscript, and what could be the reasons for deviations.  
\end{itemize}

We will not try to change the proof making it more conceptual (but see Bruce' tropical-geometric point of view in \cite{Bru26}), and we will not present applications of the strategy or intermediate results to other problems, which will certainly happen extensively in the near future: once again, Bruce \cite{Bru26} already applied the proof (methods) to the Nagata-Biran-Szemberg Conjecture. 

Open AI's proof combines four methods already well-known and in use for some, and sometimes even for a long time: Ciliberto-Miranda's degeneration method to the normal cone, as outlined in \cite{CilMir98}; calculating sections of line bundles on elliptic curves as theta functions, a classical topic (see \cite{MumTheta}); calculating linear systems on surfaces by degenerating distinct points to one fat point, as found in several papers of Laurent Evain \cite{Eva07}; and interpolation of functions on integral lattice points, as promoted by Marcin Dumnicki \cite{Dum07}.

The original contribution in the proof is the careful choice of the parameters for the degenerations that allow to put these methods together; these choices are (mostly) not motivated but just shown to work. In that respect Open AI's proof resembles the many (counter)examples recently found (or announced) by Large Language Models (see e.g. \cite{Alpoge2026Jacobian, Tao2026JacobianDigest}, \cite{OpenAI2026NavierStokes}). The tropical-geometric point of view presented by Bruce in \cite{Bru26} may provide a conceptual framework for these choices.

The main problem of Open AI's manuscript is its style, specifically the introduction of a lot of often quite informal terminology which has no counterpart in the existing literature and may actually try to imitate entries on discussion boards like MathOverflow \cite{MathOverflow}, but is neither explained nor defined properly in the text. We will not list examples of this malpractice but provide a concordance between Open AI's manuscript and the presentation in this paper, to allow comparisons by the interested reader.  

Beyond these endemic but low-level problems, the arguments unfold in a surprisingly coherent way, leading to a surprisingly simple proof. We will rewrite it to make this point, and also to provide a proper reference for further uses. 

\subsubsection*{The proof strategy}  
We give a short overview of the proof, leaving all the details for Section~\ref{proof-sec}.

\begin{itemize}
\item[(0)] In a preliminary step, the multiplicities in the points $p_i$ can all be assumed to be $\geq m$, and it remains to show that $d \geq \sqrt{r} m$. Such a homogenization argument is already present in \cite[Prop.III.1.1]{Nag65}, as cited by Open AI.
\item[(1)] The proof of the inequality for a square-number of points $r = k^2$, $k \geq 4$, is strictly speaking not necessary, because Nagata already included it in \cite{Nag59}. But Open AI uses a \textit{degeneration} argument to the normal cone of a smooth curve $C \subseteq \mathbb{P}^2_\mathbb{C}$ of degree $k$ parallel to the argument in the non-square case, thus further illustrating the power of Ciliberto-Miranda's degeneration method. In this particular situation, $k^2$ distinct points in $\mathbb{P}^2_\mathbb{C}$ are degenerated to $k^2$ distinct points on $C$ and thus to $k^2$ distinct points on the normal cone of $C$. 
\item[(2)] The proof of the non-square case starts with degenerations to the normal cone of a smooth curve $C \subseteq \mathbb{P}^2_\mathbb{C}$ of degree $3$: First, $9$ of the $r$ points are degenerated to $9$ distinct points on $C$ and thus to the normal cone, whereas the remaining $r-9$ points stay away from $C$. Then, in the same way as in the square case, we can deduce $d > 3m$. 
\item[(3)] In the next step, the remaining $r-9$ points are degenerated to a fat point on the normal cone, and the Conjecture is reduced to showing that certain linear systems on the normal cone, given by the vanishing of a collection of partial derivatives in this fat point and the $9$ points of multiplicity $\geq m$ on $C$, are empty. It is not obvious at all why not all the $r$ points at once can be degenerated to a fat point on the normal cone; the following calculations just show that it works to fix $9$ points on the cubic.
\item[(4)] It pays off to degenerate to the normal cone of an elliptic curve $C$ if you interpret it as the quotient 
\[ C_\tau = \mathbb{C}/\mathbb{Z} \cdot 2\pi i \oplus \mathbb{Z} \cdot \log \tau, \tau \in (0,1) \]
of the complex line $\mathbb{C}$ by the action of the lattice $\mathbb{Z} \cdot 2\pi i \oplus \mathbb{Z} \cdot \log \tau$. Then, sections of line bundles on $C$ can be represented by \textit{theta functions}, that are holomorphic functions on $\mathbb{C}^\ast$, the intermediate covering of $C_\tau$ of the universal covering
\[ \mathbb{C} \stackrel{\tau \mapsto e^\tau}{\longrightarrow} \mathbb{C}^\ast \rightarrow C_\tau, \]
descending to a section of the line bundle on $C_\tau$. The descent is possible if the holomorphic function satisfies a functional equation involving automorphy factors resp.\ systems of multipliers. Writing the holomorphic function on $\mathbb{C}^\ast$ as a Laurent series in the parameter $\tau$, the functional equation forces the coefficients of the series to depend on only finitely many of them. Consequently, the linear systems whose emptyness must be shown for the proof correspond to kernels in a finite-dimensional vector space $W_\tau$ of Laurent series of a linear map $J_\tau$ determined by the finitely many partial derivatives that need to vanish in the fat point. 
\item[(5)] Therefore, it suffices to verify that the linear map $J_\tau$ is injective for some choice of the parameter $\tau \in (0,1)$. Unfortunately, this is too difficult to be calculated directly. Instead, taking the limit $\tau \rightarrow 0$ (thus justifying the choice $\tau \in (0,1)$ in (4)), leads to a much simpler limit linear map $J_0$, whose injectivity immediately implies the injectivity of $J_\tau$ for $\tau$ sufficiently small.

From a geometric point of view, not needed in the calculations, $C_\tau$ degenerates to a rational nodal cubic when $\tau \rightarrow 0$. So in principle, we calculate with sections of line bundles on such a nodal cubic, once again highlighting the universality of the degeneration method.
\item[(6)] In terms of a suitable basis, whose elements are limits of Laurent series in $W_\tau$, the linear map $J_0$ is described by a matrix whose entries are evaluations of monomials in integral lattice points. Dumnicki realised the correspondence between the rank of such matrices and the existence of polynomials interpolating functions on the integral lattice points and proved a criterion deducing full rank from the shape of the set of integral lattice points in the plane (\cite[Prop.13]{Dum07}, but also see \cite[Thm.2.2]{Eck08b}).

Verifying this criterion for the shape obtained from $J_0$ requires a careful choice of the parameters involved in the constructions above, in particular of the multipier systems in the functional equations of the theta functions. It is not clear why the choices made by Open AI are among those which finally work, nor whether they are the only ones possible.
\end{itemize}

In the next section we present the details of this proof sketch. We avoid most of the proofs by contradiction used in Open AI's manuscript by applying upper semi-continuity of cohomology groups in flat families (see \cite[Thm.III.12.8]{Hart:AG}). Without this theorem, the proofs by contradiction are inevitable, so not being aware of it may be the reason for their presence in Open AI's proof. 

\subsubsection*{The Lean Formalization}
Inspecting the formalization of Nagata's Conjecture and its proof in the Theorem Prover Lean \cite{Lean} is a challenging task. First of all, to compile it from a Lean repository, we must extract the relevant parts of the code from the Lean formalizations of all the other results posted at the same time, because the whole collection of files is too large. This requires to know the dependencies between these files; fortunately, the files in the folder dedicated to Nagata's Conjecture only depend on each other and files from the Mathlib library \cite{Mathlib}.

Second, the code looks like a paradigm of AI slop: Arbitrary and mostly unstructured split-up of the material between the files, theorems with page long lists of assumptions, several versions of the same theorems with gradual changes in assumptions and conclusions, highly nested proofs whose core steps are hard to spot, and many more annoying features that make it difficult to follow the arguments.

However, the extracted code compiles, and we can check that it only depends on the classical axioms, without postulating any trivializing shortcuts. That leaves us with two tasks:
\begin{itemize}
\item Verify that the statement supposedly formalizing Nagata's Conjecture corresponds to what we understand by Nagata's Conjecture. This means looking at the notions appearing in the Conjecture, like points in the complex projective plane, very general, plane algebraic curves and multiplicities, and check whether their formalizations correspond to what we want them to describe. In full generality, this correspondence problem is difficult and unsolved, and probably unsolvable (see \cite{DDD26}). In our restricted situation, the verification can be carried out successfully by hand, with two main issues to overcome (see Sec.~\ref{corr-ssec} for details): 

First, the definition of a plane algebraic curve is non-standard, namely as an algebraic cycle and not as a divisor in a linear system. A reason for this deviation maybe that the notions of line bundles and linear systems are still missing in Mathlib, but lack of information on how Open AI proceeded to find their proofs make this difficult to ascertain. Since the formalization reduces the statement for plane algebraic curves to the equivalent statement for homogeneous polynomials, which is also equivalent to the statement for members of linear systems, this difference does not affect the trust in the correspondence of formalization and human-language statement.

Second, some definitions require algorithms, for example the dehomogenization of homogeneous polynomials, and we need to be sure that these algorithms produce the claimed outputs. This can be guaranteed by \textit{certificates}, or in more mathematical terms, proofs of the properties that the outputs are supposed to satisfy. Notions in Mathlib always come with such certificates (also referred to as their APIs, in programming slang). In the Open AI formalization, however, they are mostly missing, for example for the dehomogenization. Nevertheless, the algorithms are still simple enough to be scrutinized by hand. 
\item Compare the formalization with the natural-language proof in the manuscript. Once again, notions not yet formalized in Mathlib, like the already mentioned line bundles, linear systems and cohomology, seem to lead to deviations from the written-up arguments. Most notably, instead of a degeneration to the normal cone of a smooth curve of degree $k$ in the square case, the formalization uses the degeneration to $k$ lines intersecting in simple normal crossings. This allows a direct calculation of the involved cohomology classes without invoking the geometric framework and the cohomological machinery, but obscure the line of arguments in the formalisation. We will discuss these examples in Sec.~\ref{comp-ssec}.   
\end{itemize}

\subsubsection*{Conclusion}
After scrutinizing Open AI's manuscript and even rewriting it to remove the worst deficiencies and inaccuracies in style, and after inspecting the Lean formalization for correspondence both to the statement of Nagata's Conjecture and the proposed natural language proof, it is reasonable to declare that Nagata's Conjecture is a theorem, and its proof can closely follow the manuscript. The formalized proof mostly deviates when replacing applications of general theorems by direct calculations, which already occurs in the manuscript itself (see Rem.~\ref{upper-cont-rem}). It is tempting to speculate that these replacements happen when general theorems involve notions that are not yet present in Mathlib. 

All these findings show the severe quality issues of Open AI's outputs. The list of shortcomings is framed in terms of comprehensibilty and readability and aesthetic criteria like elegance, focussing on the gains that human mathematicians would like to draw from the material. Open AI may consider these humans concerns as irrelevant for judging the performance of their LLMs, but this is the wrong attitude: The problems actually indicate the inefficiency of the proof-finding and formalizing methods used by LLMs, obscured by their sheer computational power, but limiting their performance in the longer term. What exactly is an efficient way to find proofs and formalize them, and how to detect such a way, is still very vague and unclear at the moment. But a ``sociology of mathematical knowledge'', data mining large corpuses of formalized mathematics for the interaction of different parts of mathematics starting from theorems, definition, examples up to whole theories, is emerging (see~\cite{ABFM26}, \cite{BDF26}) and will help to identify efficient procedures.

\subsubsection*{The Use of LLMs in Mathematics and Disclaimer}
Fuelled by Open AI's continued outpouring of proof announcements for smaller and bigger conjectures the debate rages in the mathematical community on how to react to the onslaught of Large Language Models: Ignore it? Even actively denounce it? Or embrace it, and use it to produce new results, or at least digest the published material and apply it to new questions? This article suggests standards for the latter approach, and especially for the handling of Lean formalizations. In principle, this includes their improvement and even rebuild from scratch to make them comply with the standards for Lean projects provided by the Mathlib community, maintainability, right divison of material into files, APIs for new definitions, and more \cite{Mathlib-std} --- it has not happened yet for the formalization of Nagata's Conjecture. 

The article does not suggest that enforcing these standards will solve all the problems caused by the work of LLMs in mathematics. But it is built on the belief that already the use of published material is limiting or even damaging to mathematics if the standards are not met.

Ironically, this article, and all the investigations in the Open AI material, were written and carried out without using any kind of Large Language Models, except a few AI supported web searches and the production of the figures. 

\section{Open AI's Proof} \label{proof-sec}

\subsection{First Steps}  \label{prelim-ssec}
For a natural number $r \geq 10$ set
\[ U_r := \left\{ (p_1, \ldots, p_r) \in (\mathbb{P}^2_\mathbb{C})^r\ :\ 
                                                     p_i \neq p_j\ \mathrm{for\ all\ } i \neq j \right\}, \]
a Zariski-open subset of $(\mathbb{P}^2_\mathbb{C})^r$. A very general choice of points $p_1, \ldots, p_r \in \mathbb{P}^2_\mathbb{C}$ is made in this set $U_r$.

Plane algebraic curves $C \subseteq \mathbb{P}^2_\mathbb{C}$ of degree $d$ can be seen as elements of the linear system $|dL| = \mathbb{P}H^0(\mathbb{P}^2_\mathbb{C}, \mathcal{O}_{\mathbb{P}^2_\mathbb{C}}(d))$, where $L \subseteq \mathbb{P}^2_\mathbb{C}$ is a line. Their multiplicities $\mathrm{mult}_p C$ in a point $p \in \mathbb{P}^2_\mathbb{C}$ can be calculated as the order of the first non-vanishing term in the Taylor expansion around $p$ of a homogeneous polynomial $F \in H^0(\mathbb{P}^2_\mathbb{C}, \mathcal{O}_{\mathbb{P}^2_\mathbb{C}}(d))$ representing $C$. Vanishing of terms in the Taylor expansion around a point is a linear condition on the coefficients of a homogeneous polynomial, so the set 
\[ |dL; m_1p_1, \ldots, m_rp_r| \] 
of plane algebraic curves $C \subseteq \mathbb{P}^2_\mathbb{C}$ of degree $d$ with
\[ \mathrm{mult}_{p_i} C \geq m_i,\ i = 1, \ldots, r, \]
is a linear system in $|dL|$, that is, the projectivization of a $\mathbb{C}$-vector subspace $L(d; m_1p_1, \ldots, m_rp_r) \subseteq H^0(\mathbb{P}^2_\mathbb{C}, \mathcal{O}_{\mathbb{P}^2_\mathbb{C}}(d))$. 

Thus, we can reformulate Nagata's Conjecture as follows:
\begin{thm}
For $r \geq 10$ there exists a countable union $E_r$ of Zariski-closed subsets of $U_r$ with complement $U_r \setminus E_r \neq \emptyset$ such that for all $(p_1, \ldots, p_r) \in U_r \setminus E_r$ the linear system $|dL; m_1p_1, \ldots, m_rp_r|$ is empty if 
\[ d \sqrt{r} \leq m_1 + \cdots + m_r. \] 
\end{thm}

There are obvious candidates for the countably many Zariski-closed subsets of $U_r$ whose union is $E_r$: Set
\[ A_{d, \underline{m}} := \left\{ (p_1, \ldots, p_r) \in U_r\ :\ 
        \exists\ 0 \neq F \in L(d; m_1p_1, \ldots, m_rp_r) \right\}\]
for each $d \in \mathbb{Z}_{>0}$ and $\underline{m} = (m_1, \ldots, m_r) \in (\mathbb{Z}_{\geq 0})^r$.
\begin{lem} [$=$ {\cite[Lem.2.1]{OpenAI2026Nagata}}]
The $A_{d, \underline{m}}$ are Zariski-closed subsets of $U_r$.
\end{lem}
\begin{proof}
We show this on Zariski-open affine subsets $U_{r,L} \subseteq U_r$ covering $U_r$ and collecting all tuples $(p_1, \ldots, p_r)$ such that no $p_i$ lies on the line $L \subseteq \mathbb{P}^2_{\mathbb{C}}$. 

Choose homogeneous coordinates $[X:Y:Z]$ of $\mathrm{P}^2_\mathbb{C}$ such that $L = \{Z=0\}$. Then any $F \in H^0(\mathbb{P}^2_\mathbb{C}, \mathcal{O}_{\mathbb{P}^2_\mathbb{C}}(d))$ is a $\mathbb{C}$-linear combination of monomials
\[ x^ay^b,\ 0 < a, b,\ a + b \leq d, \]
where $x = \frac{X}{Z}, y = \frac{Y}{Z}$ are affine coordinates on $\mathbb{P}^2_{\mathbb{C}} - L$. The Taylor series expansions of $F$ around the points $p_i = (x_i, y_i)$, obtained by replacing $x$ with $(x-x_i) + x_i$ and $y$ with $(y-y_i) + y_i$ in $F$ and expanding, have coefficients that are linear expressions in the $\binom{d+2}{d}$ coefficients of the $x^ay^b$, and the coefficients of the linear expressions are integral polynomials in the coordinates $x_i, y_i$.

$F$ has multiplicity $\geq m_i$ in $p_i$ exactly if all the coefficients in the Taylor series expansion around $p_i$ vanish up to order $m_i - 1$, a condition algebraic in the affine coordinates of $p_i$. Thus, $U_{r,L} \cap A_{d, \underline{m}} \subseteq U_{r,L}$ is a Zariski-closed subset.   
\end{proof}

Then $E_r$ is the union of all the $A_{d, \underline{m}}$ that are proper subsets $U_r$, and we obtain another reformulation of Nagata's Conjecture: 
\begin{thm} \label{Nagata-proper-thm}
$A_{d, \underline{m}} \subsetneqq U_r$ if $d \sqrt{r} \leq m_1 + \cdots + m_r$. 
\end{thm}  

This is what we show in the end, and as a first step we reduce to the case where all the $m_i$ are equal, setting $A_{d,m,r} := A_{d, (m, \ldots, m)}$:
\begin{prop}[$=$ {\cite[Lem.2.1]{OpenAI2026Nagata}}]
$A_{d, \underline{m}} = U_r$ implies $A_{rd,m_1 + \cdots + m_r,r} = U_r$.
\end{prop}  
\begin{proof}
Shift $\underline{m}$ cyclically to
\[ \underline{m}^{(j)} = (m_1^{(j)}, \ldots, m_r^{(j)}) = (m_j, m_{j+1}, \ldots, m_r, m_1, \ldots, m_{j-1}), j = 1, \ldots, r. \]
If $A_{d, \underline{m}} = U_r$, cyclic shifts of each $(p_1, \ldots, p_r)$ also are in $A_{d, \underline{m}} = U_r$. Hence for each shift, there exists $0 \neq F^{(j)} \in H^0(\mathbb{P}^2_\mathbb{C}, \mathcal{O}_{\mathbb{P}^2_\mathbb{C}}(d))$ with $\mathrm{mult}_{p_i} F^{(j)} \geq m_i^{(j)}$. Take
\[ \overline{F} = \prod_{j=1}^r F^{(j)} \in H^0(\mathbb{P}^2_\mathbb{C}, \mathcal{O}_{\mathbb{P}^2_\mathbb{C}}(rd)); \]
we have 
\[ \mathrm{mult}_{p_i} \overline{F} \geq m_i^{(1)} + \cdots + m_i^{(r)} = m_1 + \cdots + m_r \]
and consequently each $(p_1, \ldots, p_r)$ is in $A_{rd,m_1 + \cdots + m_r,r}$.
\end{proof}  
Then the reduction is possible, because $d \sqrt{r} \leq m_1 + \cdots + m_r$ implies $rd \leq \sqrt{r}rm$, for $m = m_1 + \cdots + m_r$.        

\begin{rem}[$=$ {\cite[Cor.6.1]{OpenAI2026Nagata}}]
Nagata's Conjecture over $\mathbb{C}$ implies Nagata's Conjecture stated over arbitrary uncountable fields $\mathbb{K}$ of characteristic $0$. 

For $r \geq 10$, let $U_r(\mathbb{K})$ be the Zariski-open subset of tuples of $\mathbb{K}$-points in $(\mathbb{P}^2_\mathbb{K})^r$ such that $p_i \neq p_j$ for all $i \neq j$, and construct Zariski-closed subsets $A_{d, \underline{m}}^{(r)}(\mathbb{K}) \subseteq U_r(\mathbb{K})$ as above for $d \in \mathbb{Z}_{> 0}$, $\underline{m} = (m_1, \ldots, m_r) \in \mathbb{Z}^r_{\geq 0}$, but with polynomials $F \in H^0(\mathbb{P}^2_\mathbb{K}, \mathcal{O}_{\mathbb{P}^2_\mathbb{K}}(e))$.

By construction, the equations cutting out $A_{d, \underline{m}}^{(r)}(\mathbb{K})$ are $\mathbb{Q}$-polynomials in the (homogeneous) $\mathbb{K}$-coordinates of the $p_i$. Thus, a tuple $(p_1, \ldots, p_r) \in U_r(\mathbb{K})$ whose homogeneous $\mathbb{K}$-coordinates are algebraically independent over $\mathbb{Q}$ does not lie in any $A_{d, \underline{m}}^{(r)}(\mathbb{K})$ for which $A_{d, \underline{m}}^{(r)} \subsetneqq U_r$. Hence the latter implies $A_{d, \underline{m}}^{(r)}(\mathbb{K}) \subsetneqq U_r(\mathbb{K})$, since such tuples exist for uncountable fields $\mathbb{K}$. 

Thus, Nagata's Conjecture over $\mathbb{K}$, in the form of Thm.~\ref{Nagata-proper-thm}, can be deduced from Nagata's Conjecture over $\mathbb{C}$.  
\end{rem}

\subsection{Ciliberto-Miranda's Degeneration Method} \label{CM-meth-ssec}

We now explain how the Ciliberto-Miranda degeneration method as outlined in \cite{CilMir98} works, so that later on, we only need to describe the input data and deduce the requested conclusion from the general framework.

We first note that instead of studying the incomplete linear system $|dL; m_1p_1, \ldots, m_rp_r|$ we can blow up $\mathbb{P}^2_\mathbb{C}$ in $p_1, \ldots, p_r$, obtain the smooth complex surface $\pi : \mathrm{Bl}_{p_1, \ldots, p_r}(\mathbb{P}^2_\mathbb{C}) \rightarrow \mathbb{P}^2_\mathbb{C}$ containing the exceptional divisors $E_i$ over $p_i$, $i = 1, \ldots, r$, and consider the complete linear system of global sections of the line bundle $\mathcal{L}(d\pi^\ast L - \sum_{i=1}^r m_iE_i)$. Since
\[ \pi_\ast  \mathcal{L}(d\pi^\ast L - \sum_{i=1}^r m_iE_i) = \mathcal{O}_{\mathbb{P}^2_\mathbb{C}}(d) \otimes \bigotimes_{i=1}^r  \mathcal{O}_{\mathbb{P}^2_\mathbb{C}, p_i}/\mathfrak{m}_{p_i}^{m_i}, \]
there is a natural isomorphism
\[ \mathbb{P}H^0(\mathrm{Bl}_{p_1, \ldots, p_r}(\mathbb{P}^2_\mathbb{C}), \mathcal{L}(d\pi^\ast L - \sum_{i=1}^r m_iE_i)) \cong |dL; m_1p_1, \ldots, m_rp_r| \]
induced by the push forward $\pi_\ast$.

The first input to the method is a smooth plane algebraic curve $B \subseteq \mathbb{P}^2_\mathbb{C}$. If $B$ has degree $k$ a line $L \subseteq \mathbb{P}^2_\mathbb{C}$ intersects $B$ in a divisor $L_B$ on $B$ of degree $k$ whose associated line bundle is $\mathcal{O}_B(1)$. The normal bundle $\mathcal{N}_{B/\mathbb{P}^2_\mathbb{C}}$ is $\cong \mathcal{O}_B(k)$. 

If we blow up $B$ in the central fiber $\mathbb{P}^2_\mathbb{C} \times \{0\}$ of the family $p : \mathbb{P}^2_\mathbb{C} \times \mathbb{A}^1_\mathbb{C} \rightarrow \mathbb{A}^1_\mathbb{C}$ we obtain a family $\pi : \mathscr{X} \rightarrow \mathbb{P}^2_\mathbb{C} \times \mathbb{A}^1_\mathbb{C}$ whose generic fiber $X_t \cong \mathbb{P}^2_\mathbb{C}$, $t \in \mathbb{A}^1_\mathbb{C} - \{0\}$, and whose central fiber $X_0$ over $0 \in \mathbb{A}^1_\mathbb{C}$ consists of the strict transform $\mathbb{P}_B \cong \mathbb{P}^2_\mathbb{C}$ of $\mathbb{P}^2_\mathbb{C} \times \{0\}$ and the exceptional divisor $\mathbb{E}_B \cong \mathbb{P}(\mathscr{I}_{B \times \{0\}}/\mathscr{I}_{B \times \{0\}}^2)$ which is a ruled surface over $B$, by \cite[II.8.24]{Hart:AG}. Now,
\begin{eqnarray*}
(\mathscr{I}_{B \times \{0\}}/\mathscr{I}_{B \times \{0\}}^2)^\vee & = & 
\mathcal{N}_{B \times \{0\}/\mathbb{P}^2_\mathbb{C} \times \mathbb{A}^1_\mathbb{C}} =
\mathcal{T}_{\mathbb{P}^2_\mathbb{C} \times \mathbb{A}^1_\mathbb{C}}|_{B \times \{0\}}/\mathcal{T}_{B \times \{0\}} = \\
 & = & (q^\ast \mathcal{T}_{\mathbb{P}^2_\mathbb{C}} \oplus p^\ast \mathcal{T}_{\mathbb{A}^1_\mathbb{C}})|_{B \times \{0\}}/q^\ast \mathcal{T}_B \oplus 0 \cong
 \mathcal{N}_{B/\mathbb{P}^2_\mathbb{C}} \oplus \mathcal{O}_B,  
\end{eqnarray*}
where $q : \mathbb{P}^2_\mathbb{C} \times \mathbb{A}^1_\mathbb{C} \rightarrow \mathbb{P}^2_\mathbb{C}$ is the projection to the first factor. The isomorphism shows that the first summand parametrizes normal vectors to $B$ tangent to $\mathbb{P}^2_\mathbb{C} \times \{0\}$ whereas the second summand parametrizes normal vectors to $B$ tangent to $q$-fibers. Consequently, the surjection 
\[ \mathcal{N}_{B/\mathbb{P}^2_\mathbb{C}} \oplus \mathcal{O}_B \rightarrow \mathcal{O}_B \]
corresponds to the intersection $\mathbb{P}_B \cap \mathbb{E}_B$ on the ruled surface $\mathbb{E}_B = \mathbb{P}(\mathcal{N}_{B/\mathbb{P}^2_\mathbb{C}} \oplus \mathcal{O}_B)$. On the other hand,
\[ \mathbb{E}_B = \mathbb{P}(\mathcal{N}_{B/\mathbb{P}^2_\mathbb{C}} \oplus \mathcal{O}_B) \cong
    \mathbb{P}(\mathcal{O}_B \oplus \mathcal{N}_{B/\mathbb{P}^2_\mathbb{C}}^\vee) \cong
    \mathbb{P}(\mathcal{O}_B \oplus \mathcal{O}_B(-k)), \]
hence in the notation of \cite[V.2.8.1]{Hart:AG} the surjection corresponds to the section $C_0$ with $\mathcal{O}_{\mathbb{E}_B}(C_0)|_{C_0} \cong \mathcal{O}_B(-k)$ and $C_0.C_0 = -k^2$.

The complement $\mathbb{E}_B - C_0$ is the (geometric) line bundle $\mathbb{V}(\mathcal{N}_{B/\mathbb{P}^2_\mathbb{C}}^\vee)$ over $B$ associated to the invertible sheaf $\mathcal{N}_{B/\mathbb{P}^2_\mathbb{C}}^\vee$ (see \cite[Ex.II.5.18]{Hart:AG}). The projection $\mathcal{N}_{B/\mathbb{P}^2_\mathbb{C}} \oplus \mathcal{O}_B \rightarrow \mathcal{N}_{B/\mathbb{P}^2_\mathbb{C}}$ corresponds to its zero section $H \subseteq \mathbb{V}(\mathcal{N}_{B/\mathbb{P}^2_\mathbb{C}}^\vee)$; as a divisor on $\mathbb{E}_B$ we have $H \sim C_0 + k\pi_B^\ast L_B$ (see \cite[Prop.V.2.9]{Hart:AG}). The projection $\mathcal{N}_{B/\mathbb{P}^2_\mathbb{C}} \oplus \mathcal{O}_B \rightarrow \mathcal{N}_{B/\mathbb{P}^2_\mathbb{C}}$ also defines an affine coordinate $w_H$ on all fibers of $\mathbb{V}(\mathcal{N}_{B/\mathbb{P}^2_\mathbb{C}}^\vee)$ vanishing in $H$.
\begin{lem} \label{aff-decomp-lem}
For any $d \in \mathbb{Z}_{>0}$ a non-zero section 
\[ F \in H^0(\mathbb{E}_B, \pi_B^\ast \mathcal{O}_B(dL_B) \otimes 
                                         \mathcal{O}_{\mathbb{E}_B}(\left\lfloor \frac{d}{k} \right\rfloor C_0)) \] 
on the ruled surface $\mathbb{E}_B$ can be written as
\[ F|_{\mathbb{E}_B - C_0} = \sum_{j = 0}^{\left\lfloor \frac{d}{k} \right\rfloor} f_j w_H^j,\ 
   f_j \in H^0(B, \mathcal{O}_B(d - jk)), j = 0, \ldots, \left\lfloor \frac{d}{k} \right\rfloor \]
when restricted to $\mathbb{E}_B - C_0$.
\end{lem}
\begin{proof}
The vanishing locus of $F$ intersects each fiber of $\mathbb{E}_B \rightarrow B$ in $\left\lfloor \frac{d}{k} \right\rfloor$ points, counted with multiplicity. Thus $F$ intersects each fiber of $\mathbb{E}_B - C_0 \rightarrow B$ in at most $\left\lfloor \frac{d}{k} \right\rfloor$ points, which can be considered as the zeros of a polynomial of degree $\leq \left\lfloor \frac{d}{k} \right\rfloor$ in the affine coordinate $w_H$. Locally, the coefficients of these polynomials extend to rational functions on open subsets of $B$, which glue to a global section of $\mathcal{O}_B(d - jk)$, since $w_H$ vanishes on $H \sim C_0 + k\pi_B^\ast L_B$.  
\end{proof}

Line bundles on $\mathbb{P}_B \cong \mathbb{P}^2_\mathbb{C}$ are isomorphic to $\mathcal{O}_{\mathbb{P}^2_\mathbb{C}}(d)$, with $\mathcal{O}_{\mathbb{P}^2_\mathbb{C}}(d)|_B = \mathcal{O}_B(d)$, $d \in \mathbb{Z}$. Line bundles on $\mathbb{E}_B$ are isomorphic to $\mathcal{O}_{\mathbb{E}_B}(aC_0 + \pi_B^\ast \mathfrak{b})$, where $\mathfrak{b}$ is a divisor on $B$, with
\[ \mathcal{O}_{\mathbb{E}_B}(aC_0 + \pi_B^\ast \mathfrak{b})|_{C_0} = \mathcal{O}_B(-ka + \mathfrak{b}). \]
Then line bundles on the central fiber $X_0 = \mathbb{P}_B \sqcup \mathbb{E}_B$ are pairs of line bundles on $\mathbb{P}_B$ and $\mathbb{E}_B$ that are isomorphic when restricted to $B = \mathbb{P}_B \cap \mathbb{E}_B = C_0$ and hence of the form
\[ \mathcal{O}_{\mathbb{P}_B}(-ka + b) \sqcup \mathcal{O}_{\mathbb{E}_B}(aC_0 + b \pi_B^\ast L_B),\ a, b \in \mathbb{Z}. \]
$\mathbb{P}_B \subseteq \mathscr{X}$ is a Cartier divisor with $\mathcal{O}_\mathscr{X}(\mathbb{P}_B)|_{\mathbb{E}_B} = \mathcal{O}_{\mathbb{E}_B}(\mathbb{P}_B \cap \mathbb{E}_B) = \mathcal{O}_{\mathbb{E}_B}(C_0)$ and $\mathcal{O}_\mathscr{X}(\mathbb{P}_B)|_{\mathbb{P}_B} = \mathcal{O}_{\mathbb{P}_B}(-k)$, since $\mathcal{O}_\mathscr{X}(\mathbb{P}_B)|_{C_0} = \mathcal{O}_{\mathbb{E}_B}(C_0)|_{C_0} = \mathcal{O}_B(-k)$, and all line bundles on $\mathbb{P}_B$ are isomorphic to $\mathcal{O}_{\mathbb{P}_B}(l)$ for some $l \in \mathbb{Z}$.

Setting $\mathcal{O}_\mathscr{X}(d,a) := \pi^\ast \mathcal{O}_{\mathbb{P}^2_\mathbb{C} \times \mathbb{A}^1_\mathbb{C}}(d) \otimes \mathcal{O}_\mathscr{X}((d-a)\mathbb{P}_B)$, we conclude:
\begin{itemize}
\item $\mathcal{O}_\mathscr{X}(d,a)|_{X_t} = \mathcal{O}_{X_t}(d)$ for $t \neq 0$,
\item $\mathcal{O}_\mathscr{X}(d,a)|_{\mathbb{P}_B} = \mathcal{O}_{\mathbb{P}_B}(d) \otimes
           \mathcal{O}_{\mathbb{P}_B}((a-d)k)$, and
\item $\mathcal{O}_\mathscr{X}(d,a)|_{\mathbb{E}_B} = \pi_B^\ast \mathcal{O}_B(dL_B) \otimes \mathcal{O}_{\mathbb{E}_B}((d-a)C_0)$.
\end{itemize}

The second input is a family $\mathscr{Z} \subseteq \mathscr{X}$ of $0$-dimensional subschemes flat over $\mathbb{A}^1_\mathbb{C}$ such that for $t \neq 0$, the fiber $Z_t := \mathscr{Z}|_{X_t}$ is supported in a set of $r$ distinct points $p_{1,t}, \ldots, p_{r,t} \in \mathbb{P}^2_\mathbb{C}$, and the central fiber $Z_0 := \mathscr{Z}|_{X_0}$ is a $0$-dimensional subscheme of $X_0 = \mathbb{P}_B \cup \mathbb{E}_B$, of the same length as the $Z_t$, $t \neq 0$. By the universal property of blow ups (\cite[Thm.II.7.17]{Hart:AG}) the blow up $\widetilde{\pi} : \widetilde{\mathscr{X}} := \mathrm{Bl}_\mathscr{Z}(\mathscr{X}) \rightarrow \mathscr{X}$ of $\mathscr{X}$ in center $\mathscr{Z}$ is the irreducible and reduced family whose fibers are the blow ups $\widetilde{X}_t := \mathrm{Bl}_{Z_t}(X_t)$ of the $X_t$ in centers $Z_t$, and which is flat over $\mathbb{A}^1_\mathbb{C}$ by \cite[Prop.III.9.8]{Hart:AG}. The exceptional divisor $\widetilde{E} \subseteq \widetilde{\mathscr{X}}$ of the blow up $\widetilde{\pi}$ restricts to the exceptional divisors $\widetilde{E}_t$ on the fibers $\widetilde{X}_t$; in particular, $\widetilde{E}_t = \bigcup_{i=1}^r \widetilde{E}_{t,i}$, the union of the exceptional divisors over the $0$-dimensional subschemes $Z_{t,i}$ supported in the $p_{i,t} \in X_t$, for $t \neq 0$.

The core of Ciliberto-Miranda's method is now to apply the upper semicontinuity theorem \cite[Thm.III.12.8]{Hart:AG} to the line bundle $\widetilde{\pi}^\ast \mathcal{O}_{\mathscr{X}}(d,a) \otimes \mathcal{O}_{\widetilde{\mathscr{X}}}(-\widetilde{E})$, flat over~$\mathbb{A}^1_\mathbb{C}$:
\begin{prop} \label{CM-meth-prop}
The linear system of degree $d$ plane algebraic curves vanishing in the subscheme $Z_t \subseteq \mathbb{P}^2_\mathbb{C}$ is empty for general $t \neq 0$ if
\[ H^0(\widetilde{X}_0, \widetilde{\pi}_0^\ast \mathcal{O}_\mathscr{X}(d,a)|_{X_0} \otimes \mathscr{I}_{Z_0}) = (0). \]
\hfill $\Box$
\end{prop} 
For example, we can choose a family of points $\mathscr{Z}$ such that $Z_t$ consists of fat points of order $m_i$ supported in points $p_{i,t}$ (that is, the ideal sheaf $\mathscr{I}_{Z_t}$ is the intersection of all the $\mathfrak{m}_{p_{i,t}}^{m_i}$). Then we can conclude that the linear system $|dL; m_1p_{1,t}, \ldots, m_rp_{r,t}| = \emptyset$ for general $t \neq 0$ if $H^0(\widetilde{X}_0, \widetilde{\pi}_0^\ast \mathcal{O}_\mathscr{X}(d,a)|_{X_0} \otimes \mathscr{I}_{Z_0}) = (0)$, and in that case $A_{d, \underline{m}}^{(r)} \subsetneqq U_r$ for $\underline{m} = (m_1, \ldots, m_r)$.

\begin{rem} \label{upper-cont-rem}
The Open AI manuscript shows upper semicontinuity in each application of the method directly, by constructing the limits of sections explicitly. This may look like providing additional information, but the whole point of the method is to show that such limits cannot exist. Thus, the ``constructive'' approach leads to unnecessary proofs by contradiction.
\end{rem}

\subsection{The Square Case} \label{square-ssec}
($=$ \cite[Prop.2.3]{OpenAI2026Nagata}.) We will now show Nagata's Conjecture for a square number $r = k^2$, $k \geq 4$, of points, in the form of Thm.~\ref{Nagata-proper-thm}, with $\underline{m} = (m, \ldots, m)$ and $d \leq km$, by applying Ciliberto-Miranda's method.

Choose a smooth plane algebraic curve $B \subseteq \mathbb{P}^2_\mathbb{C}$ of degree $k$. Since $k \geq 4$, the genus of $B$ is $\geq 1$. Fix $r-1$ distinct points $a_1, \ldots, a_{r-1}$ on $B$ and let a last one $a$ vary on $B$ with $a \neq a_i$, $i = 1, \ldots, r-1$. Then $a \mapsto \mathcal{O}_B(a)$ defines an injective map $B \rightarrow \mathrm{Pic}^1(B)$ because $\mathcal{O}_B(a) \cong \mathcal{O}_B(a^\prime)$ is equivalent to $\mathcal{O}_B(a - a^\prime) \cong \mathcal{O}_B$, and this is only possible on curves of genus $0$, that is, rational curves. Therefore the line bundles $\mathcal{N}_{B/\mathbb{P}^2_\mathbb{C}}(-\sum_{i=1}^{r-1} a_i - a)$ are in 1-to-1 correspondence with the points in $B - \{a_1, \ldots, a_{r-1}\}$, an uncountable set. On the other hand, torsion points on an abelian variety like $\mathrm{Pic}^0(B)$, or more generally on complex tori, are countable, and thus we can choose $r$ distinct points $a_1, \ldots, a_r \in B$ such that the line bundle $\mathcal{N}_{B/\mathbb{P}^2_\mathbb{C}}(-\sum_{i=1}^r a_i)$ of degree $0$ is non-torsion.

Let $G_B \in \mathbb{C}[X, Y, Z]$ be a homogeneous polynomial cutting out~$B$. Consider the short exact sequence 
\[ 0 \rightarrow \mathcal{O}_{\mathbb{P}^2_\mathbb{C}} \stackrel{\cdot G_B}{\longrightarrow}
                       \mathcal{O}_{\mathbb{P}^2_\mathbb{C}}(k) \rightarrow 
                       \mathcal{O}_B(k) = \mathcal{N}_{B/\mathbb{P}^2_\mathbb{C}} \rightarrow 0. \]
Since $H^1(\mathbb{P}^2_\mathbb{C}, \mathcal{O}_{\mathbb{P}^2_\mathbb{C}}) = 0$, we have
\[ h^0(B, \mathcal{N}_{B/\mathbb{P}^2_\mathbb{C}}) = \binom{k+2}{2} - 1 = \frac{k^2 + 3k}{2} < k^2 = r, \]
since $k \geq 4$. Consequently, the evaluation map 
\[ \mathrm{ev} : H^0(B, \mathcal{N}_{B/\mathbb{P}^2_\mathbb{C}}) \rightarrow \bigoplus_{i=1}^r \mathcal{N}_{B/\mathbb{P}^2_\mathbb{C}, a_i} \]
of global sections of the normal bundle $\mathcal{N}_{B/\mathbb{P}^2_\mathbb{C}}$ into the $k^2$-dimensional $\mathbb{C}$-vector space $\bigoplus_{i=1}^r \mathcal{N}_{B/\mathbb{P}^2_\mathbb{C}, a_i}$ of normal tangent vectors at $a_i \in B \subseteq \mathbb{P}^2_\mathbb{C}$ cannot be surjective.

Choose a vector $(q_i)_i \not\in \mathrm{Im}(ev)$ with all $q_i \neq 0$, and construct a flat family of points $p_{1,t}, \ldots, p_{r,t}$, $t \in \mathbb{A}^1_\mathbb{C}$, such that $p_{i,0} = a_i$, $i = 1, \ldots r$. This is possible for example by choosing the $p_{i,t}$ on the line through $a_i$ tangent to the normal direction indicated by $q_i$. If we blow up $\mathbb{P}^2_\mathbb{C} \times \mathbb{A}^1_\mathbb{C}$ in $B \times \{0\}$ and identify fibers $X_t$ of the blow up $\mathscr{X}$ with  $\mathbb{P}^2_\mathbb{C}$ away from $t = 0$, the points $p_{i,t}$ tend to the $q_i \in \mathbb{E}_B - C_0$ for $t \rightarrow 0$, in the notation of \ref{CM-meth-ssec}. Note that $\pi_B(q_i) = a_i$, $i = 1, \ldots, r$. Letting $Z_t$ be the union of fat points of order $m$ supported in $p_{1,t}, \ldots, p_{r,t} \in X_t$ for $t \neq 0$ and $Z_0$ the union of fat points of order $m$ supported in $q_1, \ldots, q_r \in \mathbb{E}_B - C_0$ we obtain a flat family $\mathscr{Z}$ of points in $\mathscr{X}$.  

Now apply the Ciliberto-Miranda method: Setting $a := d - \left\lfloor \frac{d}{k} \right\rfloor$ in Prop.~\ref{CM-meth-prop} it remains to show that every global section
\[ F \in H^0(\widetilde{X}_0, \widetilde{\pi}_0^\ast \mathcal{O}_\mathscr{X}(d,d - \left\lfloor \frac{d}{k} \right\rfloor)|_{X_0} \otimes \mathscr{I}_{Z_0}) \] 
that vanishes with multiplicity $\geq m$ in each point $q_i \in \mathbb{E}_B - C_0$, is zero. It is enough to check this for $\pi_B^\ast \mathcal{O}_B(dL_B) \otimes \mathcal{O}_{\mathbb{E}_B}(\left\lfloor \frac{d}{k} \right\rfloor C_0))$: Sections on $X_0$ are unions of sections on $\mathbb{P}_B$ and $\mathbb{E}_B$ coinciding on $B$, and the restriction to $\mathbb{P}_B$ is $\mathcal{O}_{\mathbb{P}^2_\mathbb{C}}(d - \left\lfloor \frac{d}{k} \right\rfloor \cdot k)$ whose only global section vanishing in $B$ is $0$ because $d - \left\lfloor \frac{d}{k} \right\rfloor \cdot k < k = \deg B$.

By Lem.~\ref{aff-decomp-lem}, we know that each section $F$ of $\pi_B^\ast \mathcal{O}_B(dL_B) \otimes \mathcal{O}_{\mathbb{E}_B}(\left\lfloor \frac{d}{k} \right\rfloor C_0))$ can be written as
\[ F|_{\mathbb{E}_B - C_0} = \sum_{j = 0}^{\left\lfloor \frac{d}{k} \right\rfloor} f_j w_H^j \] 
when restricted to $\mathbb{E}_B - C_0$, where  $f_j \in H^0(B, \mathcal{O}_B(d - jk))$ for $j = 0, \ldots, \left\lfloor \frac{d}{k} \right\rfloor$ and $w_H$ is the affine coordinate on the geometric line bundle $\mathbb{V}(\mathcal{N}_{B/\mathbb{P}^2_\mathbb{C}}^\vee) = \mathbb{E}_B - C_0$ induced by $H$.
We can show that all the $f_j$ and hence $F$ are zero.
 
If $j < m$ and $f_{j+1}, \ldots, f_{\left\lfloor \frac{d}{k} \right\rfloor} = 0$, take the affine coordinate $w_H$ in fiber direction and an arbitrary coordinate along $B$ to calculate the partial derivative as 
\[ \frac{\partial^j}{\partial w_H^j} F = j!f_j, \]
by definition of $j$. Therefore,  $\mathrm{mult}_{q_i}F \geq m$ implies $\mathrm{mult}_{a_i}f_j \geq m - j$ for all $i = 1, \ldots, r$. We also have
\[ \deg \mathcal{O}_B(d-kj) = k \cdot (d - kj) \leq k^2(m-j) = r(m-j), \]
hence $\deg \mathcal{O}_B(d-kj) = r(m-j)$ and $d = km$. Thus, $f_j$ must be a section of
\[ \mathcal{O}_B(k(m-j))(-(m-j)\sum_{i=1}^r a_i) = 
   \left[\mathcal{N}_{B/\mathbb{P}^2_\mathbb{C}} (-\sum_{i=1}^r a_i)\right]^{\otimes (m-j)}. \]
Since $\mathcal{N}_{B/\mathbb{P}^2_\mathbb{C}} (-\sum_{i=1}^r a_i)$ is a non-torsion line bundle of degree $0$ by the choice of the $a_i$ and $\mathcal{O}_B$ is the only line bundle of degree $0$ with a non-zero section, we conclude $f_j = 0$. 

If $j = m$, that is, $\left\lfloor \frac{d}{k} \right\rfloor = m$, we have that $f_m \in H^0(B, \mathcal{O}_B)$ is a constant, and 
\[ F|_{\mathcal{N}_{B/\mathbb{P}^2_\mathbb{C}},a_i} = f_m \cdot (w_H - q_i)^m \]
for all $i = 1, \ldots, r$. Comparing coefficients, we see that $f_{m-1}(a_i) = - mf_m \cdot q_i$. The choice of the $q_i$ and $f_{m-1} \in H^0(B, \mathcal{N}_{B/\mathbb{P}^2_\mathbb{C}})$ imply that $f_m = 0$.

\subsection{A Weaker Bound for the Non-Square Case} \label{3m-bound-ssec}
($=$ \cite[Prop.2.4]{OpenAI2026Nagata}.)
If $d \leq 3m$ we can show $A_{d,m,r} \subsetneqq U_r$ for an aribitrary number of points $r \geq 10$.

This time, we choose a smooth plane cubic curve $B \subseteq \mathbb{P}^2_\mathbb{C}$ and $10$ distinct points $a_1, \ldots, a_{10} \in B$, completing them with $r - 10$ distinct points away from $B$ to $r$ distinct points on $\mathbb{P}^2_\mathbb{C}$.

As in~\ref{square-ssec} we can find $10$ points $q_1, \ldots, q_{10} \in \mathbb{E}_B - C_0 \subseteq X_0 \subseteq \mathscr{X}$, the blow up of $\mathbb{P}^2_\mathbb{C} \times \mathbb{A}^1_\mathbb{C}$ in $B \times \{0\}$, such that $\pi_B(q_i) = a_i$, $i = 1, \ldots, 10$, but the $q_i$ do not form a vector $(q_i)_i$ in the image of the evaluation map
\[ \mathrm{ev} : H^0(B, \mathcal{N}_{B/\mathbb{P}^2_\mathbb{C}}) \rightarrow \bigoplus_{i=1}^{10} \mathcal{N}_{B/\mathbb{P}^2_\mathbb{C}, a_i}. \]

Again as in~\ref{square-ssec}, it is enough to show that every global section
\[ F \in H^0(\mathbb{E}_B, \pi_B^\ast \mathcal{O}_B(dL_B) \otimes \mathcal{O}_{\mathbb{E}_B}(\left\lfloor \frac{d}{3} \right\rfloor C_0))  \] 
that vanishes with multiplicity $\geq m$ in each point $q_i \in \mathbb{E}_B - C_0$, is zero:  
The restriction of $\widetilde{\pi}_0^\ast \mathcal{O}_\mathscr{X}(d,d - \left\lfloor \frac{d}{k} \right\rfloor)|_{X_0})$ to $\mathbb{P}_B$ is $\mathcal{O}_{\mathbb{P}^2_\mathbb{C}}(d - \left\lfloor \frac{d}{3} \right\rfloor \cdot 3)$ whose only global section vanishing in $B$ is $0$ because as before $d - \left\lfloor \frac{d}{3} \right\rfloor \cdot 3 < 3 = \deg B$. As before, $F$ can be written as
\[ F|_{\mathbb{E}_B - C_0} = \sum_{j = 0}^{\left\lfloor \frac{d}{3} \right\rfloor} f_j w_H^j \] 
when restricted to $\mathbb{E}_B - C_0$, where  $f_j \in H^0(B, \mathcal{O}_B(d - 3j))$ for $j = 0, \ldots, \left\lfloor \frac{d}{3} \right\rfloor$ and $w_H$ is the affine coordinate on the geometric line bundle $\mathbb{V}(\mathcal{N}_{B/\mathbb{P}^2_\mathbb{C}}^\vee) = \mathbb{E}_B - C_0$ induced by $H$, and we can show that all the $f_j$ and hence $F$ are zero.

First assume that $d < 3m$, hence $\left\lfloor \frac{d}{3} \right\rfloor < m$. If $f_{j+1}, \ldots, f_{\left\lfloor \frac{d}{3} \right\rfloor} = 0$, we still have
\[ \frac{\partial^j}{\partial w_H^j} F = j!f_j, \]
by definition of $j$. Therefore,  $\mathrm{mult}_{q_i}F \geq m$ implies $\mathrm{mult}_{a_i}f_j \geq m - j$ for all $i = 1, \ldots, 10$. We also have
\[ \deg \mathcal{O}_B(d-3j) = 3 \cdot (d - 3j) \leq 9(m-j) < 10(m-j) \leq \sum_{i=1}^{10} \mathrm{mult}_{a_i}f_j, \]
which is only possible for $f_j = 0$. 

If $d = 3m$, hence $\left\lfloor \frac{d}{3} \right\rfloor = m$, then we have a constant $f_m \in H^0(B, \mathcal{O}_B)$ such that
\[ F|_{\mathcal{N}_{B/\mathbb{P}^2_\mathbb{C}},a_i} = f_m \cdot (w_H - q_i)^m \]
for all $i = 1, \ldots, 10$. Comparing coefficients, we see that $f_{m-1}(a_i) = - mf_m \cdot q_i$. The choice of the $q_i$ and $f_{m-1} \in H^0(B, \mathcal{N}_{B/\mathbb{P}^2_\mathbb{C}})$ imply that $f_m = 0$. For $j < m$ the vanishing of $f_j$ follows as above.

\subsection{Degeneration to One Fat Point} \label{deg-fat-ssec}
We use Ciliberto-Miranda's method to deduce a criterion for $A_{d,m,r} \subsetneqq U_r$ whenever $3m < d < \sqrt{r}m$, for a non-square number $r \geq 10$.

As in~\ref{3m-bound-ssec} we choose a smooth plane cubic $B \subseteq \mathbb{P}^2_\mathbb{C}$ and $10$ distinct points $a_1, \ldots, a_9, a_{10}$ on $B$. But this time, we assume that $a_1, \ldots, a_9, p_{10, t}, \ldots, p_{r,t} \in \mathbb{P}^2_\mathbb{C}$, $t \neq 0$, form an algebraic family of $r$ points over $\mathbb{A}^1_\mathbb{C}$ such that the $p_{i,t}$, $i = 10, \ldots, r$ are distinct points on a line through $a_{10}$ transversal to $B$ and all converge to $a_{10}$, hence to a point $q_{10} \in \mathbb{E}_B - C_0 \subseteq X_0$, the central fiber of the blow up $\mathscr{X}$ of $\mathbb{P}^2_\mathbb{C} \times \mathbb{A}^1_\mathbb{C}$ in $B \times \{0\}$, and $\pi_B(q_{10}) = a_{10}$.
\begin{lem}
Let $p_{1,t} = (a_{1,t}, 0), \ldots, p_{n,t} = (a_{n,t}, 0) \in \{y = 0\}$ be $n$ distinct points in $\mathbb{A}^2_\mathbb{C}$ such that $a_{i,t} \stackrel{t \rightarrow 0}{\longrightarrow} 0$. Let $\mathfrak{m}_{i,t} = (x-a_{i,t}, y) \subseteq \mathbb{C}[x,y]$ be the maximal ideal of $p_{i,t} \in \mathbb{A}^2_\mathbb{C}$ and $p_{i,t}^{(m)}$ the fat point corresponding to
\[ \mathfrak{m}_{i,t}^m = \left( (x - a_{i,t})^ky^j : 0 \leq j,k,\ k + j \geq m \right) \subseteq \mathbb{C}[x,y]. \] 
Then the limit scheme of $p_{1,t}^{(m)} \cup \cdots \cup p_{n,t}^{(m)}$ when $t \rightarrow 0$ is given by the ideal
\[ I_n^{(m)} = (x^ky^j : j \geq m\ \mathrm{or}\ k \geq n(m-j)). \]
\end{lem}  
\begin{proof}
The $0$-dimensional limit scheme must have the same length as $p_{1,t}^{(m)} \sqcup \cdots \sqcup p_{n,t}^{(m)}$, that is $n \cdot \binom{m+1}{2}$. Since the ideal sheaf of $p_{1,t}^{(m)} \sqcup \cdots \sqcup p_{n,t}^{(m)}$ is the intersection of the ideal sheaves of $p_{i,t}^{(m)}$, it contains all the products
\[ (x-a_{1,t})^{k_1} \cdots (x-a_{n,t})^{k_n}y^j,\ 0 \leq k_1, \ldots, k_n, j,\ k_i + j \geq m,\ i = 1, \ldots, n. \]
The limit of such a product when $t \rightarrow 0$ is $x^{k_1 + \cdots + k_n}y^j$, so the ideal sheaf of the limit scheme contains $I_n^{(m)}$. But $\mathcal{O}_{\mathbb{A}^2_\mathbb{C}, (0,0)}/I_n^{(m)}$ is also of length $n \cdot \binom{m+1}{2}$, hence the two ideal sheaves are the same, as claimed.
\end{proof}

The lemma implies that $r-9$ fat points of order $m$ supported in $p_{10, t}, \ldots, p_{r,t} \in X_t$ converge to a $0$-dimensional subscheme $Q \subseteq X_0$ supported in $q_{10} \in \mathbb{E}_B$ and described by the ideal sheaf $I_{r-9}^{(m)}$. Thus, $Q$ is contained in the central fiber $Z_0$ of the scheme $\mathscr{Z} \subseteq \mathscr{X}$, flat over $\mathbb{A}^1_\mathbb{C}$, obtained by taking the closure of the fibers $Z_t$ consisting of fat points of order $m$ supported $a_1, \ldots, a_9, p_{10, t}, \ldots, p_{r,t}$, over $t = 0$. The other components of $Z_0$ are fat points of order $m$ in $\mathbb{P}_B \subseteq X_0$ supported in $a_1, \ldots, a_9 \in \mathbb{P}_B \cap \mathbb{E}_B$. 

Setting $a = d - \left\lfloor \frac{d}{3} \right\rfloor$ and letting $\psi : \widetilde{\mathscr{X}} \rightarrow \mathscr{X}$ be the blow up of $\mathscr{X}$ in $\mathscr{Z}$, we can construct the line bundle
\[ \widetilde{\mathscr{L}} := \psi^\ast \mathcal{O}_\mathscr{X}(d, d - \left\lfloor \frac{d}{3} \right\rfloor)
                                           \otimes \mathcal{O}_{\widetilde{\mathscr{X}}}
                                                           (- \sum_{i=1}^9 \widetilde{E}_i - \widetilde{E}_{10}) \]
on $\mathscr{X}$, where $\widetilde{E}_1, \ldots, \widetilde{E}_9$ are the exceptional divisors over the families of fat points supported in $a_i \times \{t\}$ and $\widetilde{E}_{10}$ the exceptional divisor over the family of the $p_{10, t}, \ldots, p_{r,t}$ converging to $Q \subseteq \mathbb{E}_B$.

Note that the universal property allows to turn around the order of blowing up (the strict transforms of) $a_i \times \{t\}$ and $B$. Thus, we see that the exceptional divisor over $a_i \times \{t\}$ parametrises the normal directions to $B$ in $a_i$ and hence its strict transform $\widetilde{E}_i \subseteq \widetilde{\mathscr{X}}$ intersects $\widetilde{\mathbb{E}}_B$ in the $\pi_B$-fiber over $a_i \in C_0 \subseteq \widetilde{\mathbb{E}}_B$. Setting $P = a_1 + \cdots + a_9$, a divisor on $B$, the restriction of $\widetilde{\mathscr{L}}$ to the central fiber $\widetilde{X}_0 = \widetilde{\mathbb{P}}_B \cup \widetilde{\mathbb{E}}_B$ is given by
\[ \psi^\ast \mathcal{O}_{\mathbb{P}_B}(d - 3\left\lfloor \frac{d}{3} \right\rfloor) \otimes 
    \mathcal{O}_{\widetilde{\mathbb{P}}_B}(-m\sum_{i=1}^9 E_i) \sqcup 
    \psi^\ast \mathcal{O}_{\mathbb{E}_B}(\pi_B^\ast (dL_B - mP)
    + \left\lfloor \frac{d}{3} \right\rfloor C_0) \otimes 
    \mathcal{O}_{\widetilde{\mathbb{E}}_B}(-E_{10}) \]
where the $E_i \subseteq \widetilde{\mathbb{P}}_B$ are the exceptional divisors over $a_i$, $i = 1, \ldots, 9$, and $E_{10}$ is the exceptional divisor over $Q$ in $\widetilde{\mathbb{E}}_B$.   

A section of $\widetilde{\mathscr{L}}$ restricts to a divisor of degree $3(d - 3\left\lfloor \frac{d}{3} \right\rfloor - 3m)$ on $\widetilde{\mathbb{P}}_B \cap \widetilde{\mathbb{E}}_B \cong B$, hence the restriction to $\widetilde{\mathbb{P}}_B$ is the pullback of a section in $\mathcal{O}_{\mathbb{P}_B}(d - 3\left\lfloor \frac{d}{3} \right\rfloor - 3m)$ vanishing in the $a_i$ with multiplicity $\geq m$. Since
\[ d - 3\left\lfloor \frac{d}{3} \right\rfloor - 3m < 3 - 3m \leq 0, \]
this section must be $0$. Therefore, Prop.~\ref{CM-meth-prop} implies that $A_{d,m,r} \subsetneqq U_r$ if every global section
\[ F \in \mathcal{W}_B := H^0(\mathbb{E}_B, \mathcal{O}_{\mathbb{E}_B}(\pi_B^\ast (dL_B - mP)
    + \left\lfloor \frac{d}{3} \right\rfloor C_0)) \]
that vanishes in $Q$ is $0$. 

Let $\sigma_P \in H^0(B, \mathcal{O}_B(P))$ be a non-zero section vanishing in $P$. It exists because $\deg B = 3$, hence $g(B) = 1$. For $j = 0,1, \ldots, \left\lfloor \frac{d}{3} \right\rfloor$ set
\[ V_j  := \left\{ 
              \begin{array}{cl}
              H^0(B, \mathcal{O}_B((d - 3j)L_B - (m-j)P)) & \mathrm{if\ } 0 \leq j \leq m, \\
              \sigma_P^{j-m}H^0(B, \mathcal{O}_B((d - 3j)L_B)) & 
                                                     \mathrm{if\ } m < j \leq \left\lfloor \frac{d}{3} \right\rfloor.
              \end{array}
              \right.  \]
As before, $F \in \mathcal{W}_B$ can be written as 
\[ F|_{\mathbb{E} - C_0} = \sum_{j = 0}^{\left\lfloor \frac{d}{3} \right\rfloor} g_jw_H^j, \]
where $g_j \in V_j$ and $w_H$ is the affine coordinate induced by $H$.

Scaling $w_H(q_{10}) = 1$ and choosing coordinates $a_{10}e^x, e^y = w_H$ around $q_{10} \in \pi_B^{-1}(a_{10})$, we can write
\[ F = H_F(x,y) = \sum_{j = 0}^{\left\lfloor \frac{d}{3} \right\rfloor} g_j(a_{10}e^x)e^{jy}. \]
Setting $I := \left\{ (u,v) \in \mathbb{Z}^2 : 0 \leq v < m,\ 0 \leq u < (r-9)(m-v) \right\}$ we obtain a $\mathbb{C}$-linear map
\[ J_B : \mathcal{W}_B \rightarrow \mathbb{C}^I,\ 
           F \mapsto \left[ \frac{\partial^u}{\partial x^u} \frac{\partial^v}{\partial y^v} 
                                                                                                              H_F(x,y) \right]_{(u,v) \in I}. \]
\begin{lem}[$=$ {\cite[Lem.4.1]{OpenAI2026Nagata}}] \label{inj-lem}
$A_{d,m,r} \subsetneqq U_r$ if $J_B : \mathcal{W}_B \rightarrow \mathbb{C}^I$ is injective.
\end{lem}                                                                                                                                                                                                                                                                                                                                
\begin{proof}
$F \in \mathcal{W}_B$ vanishes in $Q$ if $F \in \ker(J_B)$. 
\end{proof}

\subsection{Theta Functions} \label{theta-ssec}
We will check the injectivity of $J_B : \mathcal{W}_B \rightarrow \mathbb{C}^I$ by fixing a basis of the $\mathbb{C}$-vector space $\mathcal{W}_B$ and calculating the rank of the matrix describing the $\mathbb{C}$-linear map $J_B$ in terms of this basis (and the standard basis of $\mathbb{C}^I$). Basis vectors of $\mathcal{W}_B$ are global sections of line bundles on the smooth elliptic curve $B$, and we will represent them by \textit{theta functions}.

The theory of theta functions is classical (see e.g. \cite{MumTheta}) and extensive, but only their definition and representation by Laurent series is used, invoking on the way several classical convergence criteria for series and infinite products from the theory of functions in one complex variable (see e.g. \cite{FL92}).

Specific choices of the available parameters, including the smooth elliptic curve $B$ and the points $a_i, \ldots, a_{10} \in B$, make the calculation of the rank of the matrix describing $J_B$ easier. In particular, let $\tau \in (0,1)$ and consider the elliptic curve 
\[ E_\tau = \mathbb{C}/2\pi i \cdot \mathbb{Z} + \log \tau \cdot \mathbb{Z}, \] 
the quotient of $\mathbb{C}$ by the action of the lattice $2\pi i \cdot \mathbb{Z} + \log \tau \cdot \mathbb{Z}$. The quotient map factorizes through the exponential covering map $\mathbb{C} \stackrel{z \mapsto e^z}{\longrightarrow} \mathbb{C}^\ast$ and 
\[ \pi_\tau : \mathbb{C}^\ast = \mathbb{C}/2\pi i \cdot \mathbb{Z} \rightarrow E_\tau = \mathbb{C}^\ast/\tau^\mathbb{Z}, \]
the quotient map of $\mathbb{C}^\ast$ by the $\mathbb{Z}$-action generated by $z \mapsto \tau \cdot z$. Note that every such elliptic curve $E_\tau$ can be embedded as a smooth plane algebraic curve of degree $3$ in $\mathbb{P}^2_\mathbb{C}$ (see \cite[VII.8]{FL92}), hence all the $E_\tau$ are possible choices for $B$. 

For $n \in \mathbb{Z}$, $\gamma \in \mathbb{C}^\ast$ a line bundle $D_\tau(n,\gamma)$ on $E_\tau$ can be constructed as quotient of the trivial line bundle $\widetilde{p} : \mathbb{C}^\ast \times \mathbb{C} \rightarrow \mathbb{C}$ by the $\mathbb{Z}$-action generated by 
$(z,t) \mapsto (\tau z, \gamma z^{-n}t)$. The quotient map descends to $\pi_\tau$:
\[ \begin{tikzcd} 
    \mathbb{C} \times \mathbb{C}^{\ast} \arrow[r] \arrow[d, "\widetilde{p}"'] & 
                                                                                            D_{\tau}(n,\gamma) \arrow[d, "p"] \\ 
    \mathbb{C}^{\ast} \arrow[r, "\pi_{\tau}"'] & E_{\tau}. 
    \end{tikzcd} \]
    
Let $U, V \subseteq \mathbb{C}^\ast$ be open subsets such that 
\[ \pi_\tau|_U : U \rightarrow E_\tau\ \mathrm{and}\ \pi_\tau|_V : V \rightarrow E_\tau \] 
are embeddings. Then 
\[ \pi_U(n, \gamma) : U \times \mathbb{C} \stackrel{\cong}{\longrightarrow} p^{-1}(\pi_\tau(U))\   
    \mathrm{and}\ 
    \pi_V(n, \gamma) : V \times \mathbb{C} \stackrel{\cong}{\longrightarrow} p^{-1}(\pi_\tau(V)) \] 
are trivialisations over $\pi_\tau(U)$ and $\pi_\tau(V)$. If $x \in \pi_\tau(U) \cap \pi_\tau(V)$ with $x_U \in U$, $x_V \in V$ and $\pi_\tau(x_U) = x = \pi_\tau(x_V)$, then $x_V = \tau^k x_U$ for some $k\in \mathbb{Z}$. Then the transition map around $x$ with respect to the trivializations over $U$ and $V$ as above is given by
\[ (x_U,t) \mapsto (x_V, \gamma^{-k}x_U^{nk}t). \] 
By combining the transition maps we obtain an isomorphism
\[ D_\tau(n,\gamma) \otimes D_\tau(n^\prime,\gamma^\prime) \cong D_\tau(n + n^\prime,\gamma\gamma^\prime). \]
Global sections of $D_\tau(n,\gamma)$ correspond bijectively to holomorphic functions $f : \mathbb{C}^\ast \rightarrow \mathbb{C}$ satisfying
\[ f(\tau z) = \gamma z^{-n} f(z). \]
These are exactly the theta functions of level $n$, with multiplier $\gamma$.
\begin{lem}[$=$ {\cite[Lem.3.3]{OpenAI2026Nagata}}] \label{theta-div-lem}
If the not necessarily distinct points $p_1, \ldots, p_n \in E_\tau$ are represented by $a_1, \ldots, a_n \in \mathbb{C}^\ast$ then there is a global section $\sigma_{\tau; p_1, \ldots, p_n}$ of $D(n, (-1)^n \prod_{i=1}^n a_i)$, with zeros exactly in the $p_i$, of multiplicity equal to the number of times that $p_i$ appears among the $p_1, \ldots, p_n$.
\end{lem}  
\begin{proof}
The infinite products in
\[ \Theta_\tau(z) := \prod_{k=0}^\infty (1 - \tau^k z) \prod_{k=1}^\infty (1 - \tau^k/z) \]
converge for $z \in \mathbb{C}^\ast$: Since $\tau \in (0,1)$ by assumption and $\lvert \log(1+u) \rvert \leq \frac{4}{3}\lvert u \rvert$ for $u$ close enough to $0$, the two series $\sum_{k=0}^\infty \log(1 - \tau^k z)$ and $\sum_{k=1}^\infty \log(1 - \tau^k/z)$ converge. Since
\[ \Theta_\tau(\tau z) = \prod_{k=0}^\infty (1 - \tau^{k+1} z) \prod_{k=1}^\infty (1 - \tau^{k-1}/z) =
    \Theta_\tau(z) \cdot \frac{1 - \frac{1}{z}}{1-z} = -z^{-1} \Theta_\tau(z),  \]
the holomorphic function $\Theta_\tau : \mathbb{C}^\ast \rightarrow \mathbb{C}$ corresponds to a global section of $D_\tau(1,-1)$ with exactly one simple zero in the point of $E_\tau$ represented by $1$. Then
\[ \Theta_\tau\left(\tau \cdot \frac{z}{a}\right) = \Theta_\tau\left(\frac{z}{a}\right) \cdot (-a \cdot z^{-1}) \]
implies that $z \mapsto \Theta_\tau\left(\frac{z}{a}\right)$ corresponds to a global section of $D_\tau(1,-a)$ with exactly one simple zero in the point of $E_\tau$ represented by $a$.

Taking tensor products shows the claim.
\end{proof}

Consequently, for every $\eta \in \mathbb{C}^\ast$ and embedding $E_\tau \subseteq \mathbb{P}^2_\mathbb{C}$, we have 
\[ D_\tau(3, \eta) \cong \mathcal{O}_{E_\tau}(1). \]

\begin{prop}[$=$ {\cite[Prop.3.2]{OpenAI2026Nagata}}] \label{theta-basis-prop}
$H^0(E_\tau, D_\tau(n, \gamma)) = n$ for $n > 0$.
\end{prop}
\begin{proof}
Holomorphic functions $f : \mathbb{C}^\ast \rightarrow \mathbb{C}$ have a unique Laurent series expansion $f(z) = \sum_{\nu \in \mathbb{Z}} c_\nu z^\nu$ (apply \cite[Satz.VI.1.1]{FL92} with $r=0$ and $R= \infty$). The functional equation that makes $f$ into a global section of $D_\tau(n, \gamma)$ implies for the Laurent series that
\[ f(\tau z) = \sum_{\nu \in \mathbb{Z}} c_\nu \tau^\nu z^\nu = \sum_{\nu \in \mathbb{Z}} \gamma c_\nu z^{\nu - n} = \gamma z^{-n} f(z), \]
hence $c_\nu \tau^\nu = \gamma c_{\nu+n}$, that is $c_{\nu+n} = \gamma^{-1}\tau^\nu c_\nu$ and $c_{\nu-n} = \gamma \tau^{n-\nu}c_\nu$.

Thus, $n$ successive Laurent series coefficients uniquely determine the complete Laurent series expansion of $f$. Conversely, any choice of $n$ successive coefficients yields a converging Laurent series, by using the recursion: For a constant $C > 0$,
\[ \lvert c_{\nu+kn} \rvert = \lvert \gamma^{-k} \tau^{k\nu + nk(k-1)/2} c_\nu \rvert = 
    \lvert \gamma \rvert^{-k} \exp(\log \tau (k\nu + nk(k-1)/2) \leq \exp(-Ck^2),  \]
and the usual convergence criteria can be applied to both the principal part ($k \rightarrow -\infty$) and the regular part ($k \rightarrow \infty$) of the Laurent series.

Thus, the vector space of global sections of $D_\tau(n, \gamma)$ corresponds to an $n$-dimensional complex vector space of Laurent series.
\end{proof}

We fix further parameters: The points $a_1, \ldots, a_9, a_{10} \in \mathbb{C}^\ast$ are determined by real numbers $0 < x_1 < \cdots < x_9 < x_0 := \frac{1}{2}$ such that $\sum_{i=1}^9(x_0-x_i)$ is sufficiently small, by setting $a_i := \tau^{x_i}$, $i = 1, \ldots, 9$, and $a_{10} = \tau^{x_0}$. If $p_i \in E_\tau$ are the points represented by the $a_i$, we set $P_\tau := \sum_{i=1}^9 p_i$, and Lem.~\ref{theta-div-lem} yields a global section $\sigma_{P_\tau} := \sigma_{\tau; p_1, \ldots, p_9}$ of $\mathcal{O}_{E_\tau}(P_\tau) \cong D_\tau(9, - \tau^{\sum_{i=1}^9 x_i})$.

We also choose a multiplier for $\mathcal{O}_{E_\tau}(1) \cong D_\tau(3, -\tau^\eta)$ as 
\[ \eta := \frac{1}{3}(\sum_{i=1}^9 x_i + 3(\sqrt{r} - 3)). \] 
Then $\mathcal{O}_{E_\tau}(3) \otimes \mathcal{O}_{E_\tau}(-P_\tau) \cong D_\tau(0, \tau^{3(\sqrt{r} - 3)})$.

To find a basis of $\mathcal{W}_\tau := \mathcal{W}_{E_\tau}$, we need a basis of sections of 
\[ H^0(E_\tau, \mathcal{O}_{E_\tau}(d - 3j) \otimes \mathcal{O}_{E_\tau}(-(m-j)P_\tau) = 
   H^0(E_\tau, \mathcal{O}_{E_\tau}(d - 3m) \otimes \mathcal{O}_{E_\tau}(3L_{E_\tau} - P_\tau)^{\otimes (m-j)}) \] 
and multiply them with $w_H^j$, for $0 \leq j \leq m$, and we need a basis of sections of
\[ H^0(E_\tau, \mathcal{O}_{E_\tau}(d - 3j)) \]
and multiply them with $\sigma_{P_\tau}^{j-m}w_H^j$, for $m < j \leq \left\lfloor \frac{d}{3} \right\rfloor$.
(The arguments follow \cite[Lem.4.2 \& Prop.4.3]{OpenAI2026Nagata}).

In the first case, we construct basis sections $\sigma_{l,\tau}^{(j)}$ of 
\[ D_\tau(3(d-3m), \tau^{(d-3m)\eta + 3(m-j)(\sqrt{r}-3)}) \] 
as in Prop.~\ref{theta-basis-prop}, by setting the Laurent series coefficient $c_l := \tau^{x_0 l}$, where
\[ (d-3m)\eta + 3(m-j)(\sqrt{r}-3) - 3(d - 3m)x_0 =: l_j < l \leq l_j + 3(d-3m). \]
In the second case, we construct basis sections $\sigma_{l,\tau}^{(j)}$ of 
$D_\tau(3(d-3j), \tau^{(d-3j)\eta})$ as in Prop.~\ref{theta-basis-prop}, by setting the Laurent series coefficient $c_l := \tau^{x_0 l}$, where
\[ (d-3j)\eta - 3(d - 3j)x_0 =: l_j < l \leq l_j + 3(d-3j), \]
and multiply with $\sigma_{P_\tau}^{\otimes (j-m)}$. 

If $\left\lfloor \frac{d}{3} \right\rfloor = \frac{d}{3}$, we choose $\sigma_{0,\tau}^{(d/3)} \equiv 1$ and multiply with 
$\sigma_{P_\tau}^{\otimes (\frac{d}{3}-m)}$.

The resulting basis vectors of $\mathcal{W}_\tau$ are called $E_{j,l,\tau}$.

\begin{rem}
Strictly speaking, the results above also require the use of GAGA theorems (see~\cite[App.B, Thm.2.1]{Hart:AG}), at least for elliptic curves, since we calculate holomorphic global sections of line bundles on them, but require algebraic sections.
\end{rem}

\subsection{Degeneration to a Nodal Cubic} \label{nodal-deg-ssec}
In the coordinates $(\tau^{x_0}e^x, e^y)$ around $q_{10} \in \mathbb{E}_\tau$, the sections $E_{j,l,\tau}$ yield functions $H_{j,l,\tau}(x,y)$, and the entries of the matrix describing $J_\tau$ in terms of the basis $\{E_{j,l,\tau}\}$ (and the standard basis of $\mathbb{C}^I$) are
\[ \frac{\partial^u}{\partial x^u} \frac{\partial^v}{\partial y^v} H_{j,l,\tau}(x,y),\ (u,v) \in I, \]
see~\ref{deg-fat-ssec}. Thus, the matrix of $J_\tau$ is of size $\lvert I \rvert \times \lvert S \rvert$, where
\begin{eqnarray*} 
S & := & \bigcup_{j=0}^m \left\{ (j,l) : l \in \mathbb{Z}, l_j < l < l_j + 3(d-3m) \right\}\ \cup \\
   &     &   \bigcup_{j=m+1}^{\left\lfloor \frac{d}{3} \right\rfloor} \left\{ (j,l) : 
                          l \in \mathbb{Z}, l_j < l < l_j + 3(d-3j) \right\} \cup \left\{ (j,0) : d = 3j \right\}
   \subseteq \mathbb{Z}^2, 
\end{eqnarray*}
using the notation of~\ref{theta-ssec}.

Calculating the rank of $J_\tau$ directly seems still out of reach. Instead, letting $\tau$ tend to $0$ we will show that the limit matrix $J_0$ has maximal rank, and then continuity implies that the same is true for $J_\tau$, at least if $0 < \tau \ll 1$. Geometrically, $\tau \rightarrow 0$ corresponds to a degeneration of $E_\tau$ to a nodal plane cubic curve $E_0$, and $J_0$ can be interpreted as a linear map on a linear system  of $E_0$. This certainly is a more conceptual framework for the following calculations, but whether it simplifies them is not obvious.

\begin{lem}
Consider the sections $\sigma_{P_\tau}$ and $\sigma_{l,\tau}^{(j)}$ constructed in Sec.~\ref{theta-ssec}. Then:
\begin{itemize}
\item[(a)] $\sigma_{P_\tau}(\tau^{x_0}e^x) \stackrel{\tau \rightarrow 0}{\longrightarrow} 1$, and its derivatives with respect to $x$ tend to $0$ if $\tau \rightarrow 0$.
\item[(b)] $\sigma_{l,\tau}^{(j)}(\tau^{x_0}e^x) \stackrel{\tau \rightarrow 0}{\longrightarrow} e^{lx}$, and its derivatives with respect to $x$ tend to the corresponding derivative of $e^{lx}$ when $\tau \rightarrow 0$.
\end{itemize}
\end{lem}
\begin{proof}
Since $\Theta(z)$ in the proof of Lem.~\ref{theta-div-lem} is holomorphic, we can derive and take limits when $\tau \rightarrow 0$ interchangeably and component-wise. The first claim follows.

For the second claim, let $\mu_j$ denote the exponent of the multiplier $\tau^{\mu_j}$ used to define the line bundle on $E_\tau$ of which $\sigma_{l,\tau}^{(j)}$ is a global section, and let $n$ denote the level of the line bundle. Then
\[ \sigma_{l,\tau}^{(j)}(\tau^{x_0}e^x) = \sum_{k \in \mathbb{Z}} 
                                                                  \tau^{k(l - \mu_j + nx_0) + nk(k-1)/2} \cdot e^{x(l+kn)}. \]
Since the series converges uniformly in $\tau$ and $x$, as the exponent of $\tau$ grows quadratically in $k$ for $k \rightarrow -\infty$ and $k \rightarrow \infty$, the series converges to the term whose $\tau$-exponent is $0$ when $\tau \rightarrow \infty$, that is, the term with $k = 0$. Hence the limit is $e^{lx}$. The uniform convergence also implies 
\[ \frac{\partial^k}{\partial x^k} \sigma_{l,\tau}^{(j)}(\tau^{x_0}e^x) 
   \stackrel{\tau \rightarrow 0}{\longrightarrow} l^k e^{lx}. \]
\end{proof} 

Applying the lemma we see that $J_0$ has entry $l^u j^v$ in column $(j,l) \in S$ and row $(u,v) \in I$.

\subsection{Interpolation of Functions on Lattice Points}
To calculate the rank of a matrix whose entries are monomials evaluated in lattice points of $\mathbb{Z}^2$, we use the idea of Dumnicki~\cite{Dum07}: The rank is the dimension of the vector space spanned by polynomials made up of monomials in a row, interpolating the monomial values at the lattice points. This relies on the following criterion:
\begin{lem} [$=$ {\cite[Lem.5.1]{OpenAI2026Nagata}}] \label{lattice-interpol-lem}
Let $q, m \in \mathbb{Z}_{> 0}$ and $S \subseteq \mathbb{Z}^2$ a finite set.

For $l \in \mathbb{Z}$, set $N_l := \#(\mathbb{Z} \times \{l\} \cap S)$ and call it the row size of $S$ at height $l$. 

Assume $N_l \leq m$ and
\[ \# \{l : N_l \geq t\} \leq q(m-t+1)\ \mathrm{for}\ 1 \leq t \leq m,\ t \in \mathbb{Z}. \]
Then every function $S \rightarrow \mathbb{C}$ is the restriction to $S$ of  a polynomial in
\[ \mathcal{P}_{q,m} = \mathrm{span}_\mathbb{C} \{X^uY^v : 0 \leq v \leq m,\ 0 \leq u < q(m-v) \}
    \subseteq \mathbb{C}[X,Y]. \]
\end{lem} 
\begin{proof}
There is nothing to show for $S = \emptyset$. If $S \neq \emptyset$, order the heights of elements in $S$ to $l_1, \ldots, l_n$ such that the row sizes $N := N_1, \ldots, N_n$ are non-decreasing.

Then the first $i$ rows have size $\geq N_i$, and hence 
\[ i \leq \# \{k : N_k \geq N_i\} \leq q(N - N_i + 1). \]
Set $Q_i(X) := \prod_{k=1}^{i-1} (X - l_k)$, where the empty product is $1$. Then $Q_i(l_k) = 0$ for all $1 \leq k < i$ and $Q_i(l_i) \neq 0$.

Let $f : S \rightarrow \mathbb{C}$ be a function. For each $i = 1, \ldots, n$, univariate polynomial interpolation iteratively yields a polynomial $P_i(Y)$ of degree $\leq N_i - 1$ such that
\[ P_i(j) = \left[ f(j,l_i) - \sum_{k < i} Q_k(l_i) P_k(j) \right] \cdot Q_i(l_i)^{-1}\ \mathrm{for\ all\ } (j,l_i) \in S.  \]
Then $Q_i(X)P_i(Y)$ is a $\mathbb{C}$-linear span of monomials $X^uY^v$ with 
\[ 0 \leq v \leq N_i - 1 < m\ \mathrm{and\ } u \leq i-1 < q(m - N_i + 1) \leq q(m-v), \]
by assumption. Thus,
\[ \sum_{k=1}^n Q_k(X)P_k(Y) \in \mathcal{P}_{q,m}\ \mathrm{and\ } \sum_{k=1}^n Q_k(l_i)P_k(j) = f(j,l_i). \]
\end{proof} 

\begin{rem} \label{err-1-5-rem}
A version of this lemma was presented by Dumnicki in \cite[Prop.13]{Dum07} for specific examples, but it was generalized and made more explicit in \cite[Thm.2.2]{Eck08b}, which e.g.\ contains the condition on the row lengths. Also note that the proof of \cite[Lem.5.1]{OpenAI2026Nagata} contains an error when calculating the interpolating polynomial.
\end{rem}

\begin{thm}[$=$ {\cite[Lem.5.2 \& Lem.5.3 \& Lem.5.4]{OpenAI2026Nagata}}] \label{J_0-inj-thm}
Let $S, I \subseteq \mathbb{Z}^2$ be the lattice subsets defined in Sec.~\ref{nodal-deg-ssec} and~\ref{deg-fat-ssec}.

Every function $S \rightarrow \mathbb{C}$ is a linear combination of the functions given by the rows of the $\lvert I \rvert \times \lvert S \rvert$-matrix $J_0$.
\end{thm}
\begin{proof}
Set $\rho := 3(\sqrt{r} - 3)$ and define the quadrilateral $D_m \subseteq \mathbb{R}^2$ as the convex hull of the four vertices
\[ (0,0),\ (0,m\rho),\ (m,0)\ \mathrm{and\ } 
    P = \left( (1 + \rho/9)m, -\rho(1 + \rho/9)m \right) \in \mathbb{R}^2. \]
The slope of the line through $(0,m\rho)$ and $(m,0)$ is $-\rho$, as is the slope of the parallel line through $(0,0)$ and $P$, and the line through $(m,0)$ and $P$ has slope $-\rho-9$.

\begin{figure}[ht] \label{reord-shape-fig}
\centering 
\resizebox{\textwidth}{!}{

\begin{tikzpicture}[scale=0.8] 
\node at (2,-5) {(a)}; 

\draw[->] (-1,0) -- (5,0); 
\draw[->] (0,-4) -- (0,3); 

\draw (-0.08,2) -- (0.08,2); \node[left] at (0,2) {$m\rho$}; 
\draw (-0.08,-2) -- (0.08,-2); \node[left] at (0,-2) {$-m\rho$}; 
\draw (3,-0.08) -- (3,0.08); \node[below] at (3,0) {$m$}; 


\fill[gray!25, fill opacity = 0.3] (0,0) -- (0,2) -- (3,0) -- (4.5,-3) -- cycle; 
\draw[red,thick] (0,0) -- (0,2) -- (3,0) -- (4.5,-3) -- cycle; 
\node[right] at (4.5,-3) {$P$}; 

\draw[dashed] (0,-2) -- (3,-2); \draw[dashed] (3,0) -- (3,-2); 
\draw[dashed] (3,-2) -- (3.75,-2.2); \draw[dashed] (3.75,-2.2) -- (3,0); 
\fill (3.75,-2.2) circle (1.5pt); 

\draw[->] (1.2,-1.3) -- (1.5,-1); \node at (1.2,-1.5) {slope $-\rho$}; 
\draw[->] (2.1,1.8) -- (1.5,1.0); \node at (2.0,2.1) {slope $-\rho$}; 
\draw[->] (4.2,-1) -- (3.75,-1.5); \node[right] at (4.25,-1) {slope $-\rho-9$}; 
\draw[->] (4.5,-2.1) -- (3.75,-2.2); \node[right] at (4.55,-2.1) {$(d/3,-l_0)$}; 
\end{tikzpicture} 

\hspace{1cm} 

\begin{tikzpicture}[scale=0.8] 
\node at (2,-5) {(b)}; 

\draw[->] (-1,0) -- (5,0); \draw[->] (0,-4) -- (0,3); 

\draw (-0.08,2) -- (0.08,2); \node[left] at (0,2) {$m\rho$}; 
\draw (-0.08,-3) -- (0.08,-3); \node[left] at (0,-3) {$-m\rho(1+\rho/9)$}; 
\draw (3,-0.08) -- (3,0.08); \node[below] at (3,0) {$m$}; 

\fill[gray!25, fill opacity = 0.3] (0,-3) -- (0,2) -- (3,0) -- cycle; 
\draw[red,thick] (0,-3) -- (0,2) -- (3,0) -- cycle; 
\end{tikzpicture} 

\hspace{1cm} 

\begin{tikzpicture}[scale=0.8] 
\node at (2,-5) {(c)}; 

\draw[->] (-1,0) -- (5,0); \draw[->] (0,-4) -- (0,3); 

\draw (-0.08,2) -- (0.08,2); \node[left] at (0,2) {$m\rho$}; 
\draw (-0.08,-3) -- (0.08,-3); \node[left] at (0,-3) {$-m\rho(1+\rho/9)$}; 
\draw (3,-0.08) -- (3,0.08); \node[below] at (3,0) {$m$}; 
\draw (2.5,-0.08) -- (2.5,0.08); \node[below] at (2.5,0) {$t$}; 

\draw[red,thick] (0,-3) -- (0,2) -- (3,2) -- cycle; 

\fill[gray!25, fill opacity = 0.3] (2.5,1.16) -- (2.5,2) -- (3,2) -- cycle; 

\draw[dashed] (3,2) -- (3,0); \draw[dashed] (2.5,2) -- (2.5,0); 
\draw[dashed] (2.5,1.16) -- (0,1.16); \node[left] at (0,1.16) {$m\rho - (r-9)(m-t)$};
\end{tikzpicture} 
}

\caption{(a) Polygon enclosing $S$, (b) First Reordering, \\ (c) Final reordering.} 

\end{figure}
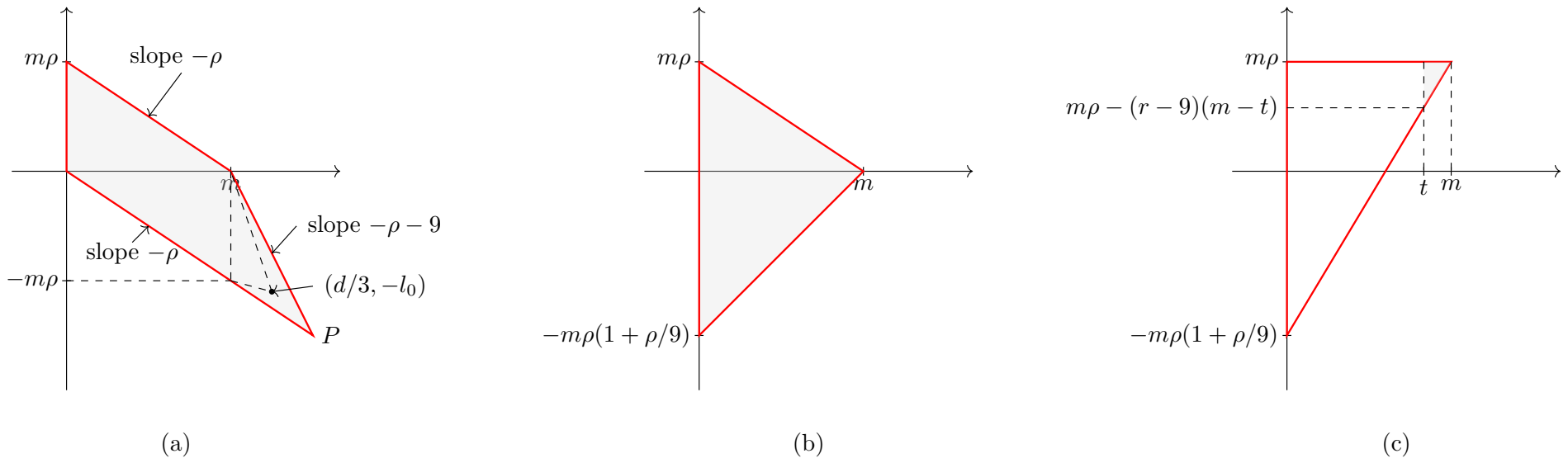

The theorem is shown if we can prove that 
\[ S \subseteq (0,l_0) + \lambda \cdot D_m, \]
where $l_0$ is the lower bound for the coordinate $l$ in the lattice points $(0,l) \in S$, and that $\lambda \cdot D_m$ satisfies the criterion of Lem.~\ref{lattice-interpol-lem}.

For the inclusion of $S$ and $0 \leq j \leq m$, we have $(j,l) \in S$ exactly if 
\[l_j < l \leq l_j + 3(d - 3m), \] 
where
\[ l_j = (d - 3m)\eta + (m-j)\rho - 3(d - 3m)x_0  = -\rho \cdot j + (d - 3m)\eta + m\rho - 3(d - 3m)x_0. \]
In particular, $l_0 = (d - 3m)\eta + m\rho - 3(d - 3m)x_0$. Since $3(d - 3m) < m\rho$, we have 
$(j,l) \in (0,l_0) + D_m$, and $(m,0) \not\in S$.

For $m < j \leq d/3$ we have $(j,l) \in S$ exactly if $l_j < l \leq l_j + 3(d-3j)$, and 
\[ l_j = (d-3j)\eta - 3(d - 3j)x_0 = (-3\eta + 9x_0) \cdot j + d\eta - 3dx_0, \]
whereas 
\[ l_j + 3(d-3j) = (-3\eta + 9x_0 - 9) \cdot j + d(\eta + 3) - 3dx_0. \]
The slope of the lower bound for this range of $l$, linear in $j$, is
\[ 3\eta + 9x_0 = -\sum_{i=1}^9 x_i + 9x_0 - \rho, \]
and we can choose $0 < -\sum_{i=1}^9 x_i + 9x_0$ as small as needed. The upper and the lower bound meet in the point $(d/3, 0)$, which is contained in the interior of $(0,l_0) + D_m$: This is a consequence of $(1 + \rho/9)m > d/3$, the fact that the slope of the lower bound is larger than the slope $-\rho$ of the line through $(0,0)$ and $P$, and the fact that the slope of the line through $(m,0)$ and $(d/3, -l_0)$ is $< -\rho - 9$. The latter requires a sufficiently small $-\sum_{i=1}^9 x_i + 9x_0$, because then $(d - 3m)(9 + 9x_0 - \sum_{i=1}^9 x_i) < 3m\rho$ follows from $(d - 3m)9 < 3m\rho$.

All this shows $S \subseteq D_m$, and since $d - 3m < \rho m$, the vertices of $D_m$ do not lie in $S$, hence for $\lambda < 1$ sufficiently close to $1$ we also have $S \subseteq \lambda \cdot D_m$.

To verify the criterion of Lem.~\ref{lattice-interpol-lem} we ``reorder'' the shape $\lambda \cdot D_m$ to a rectangular triangle of height $\lambda m$ and base length $m\rho + \rho(1 + \rho/9)m = m\rho(2 + \rho/9)$, hence with slope of hypothenuse equal to $\frac{9\lambda}{18\rho + \rho^2}$, such that horizontal slices of $\lambda \cdot D_m$ correspond to horizontal slices of this triangle. In particular, every horizontal slice of $\lambda \cdot D_m$ has length $\leq \lambda m < m$ and thus can contain at most $m$ integral values --- the first condition of Lem.~\ref{lattice-interpol-lem} is satisfied. 

The second condition follows because horizontal slices in the rectangular triangle are $> t$ over an interval on the base of length $\frac{18\rho + \rho^2}{9\lambda} (\lambda m - t) = (r-9)(m - t/\lambda)$. Thus, this interval contains at most $(r-9)(m - t + 1)$ integers if $\lambda < 1$ is sufficiently close to $1$, as required.

Note that the last conclusion can only be drawn if the ``reordering'' of the horizontal slices preserves distances on the base. This is obvious for the intermediate reordering in Fig.~\ref{reord-shape-fig}.
\end{proof}
Thus, the (row) rank of $J_0$ is $\lvert S \rvert$, therefore $\lvert S \rvert \leq \lvert I \rvert$, the number of rows, and since $\lvert S \rvert$ is the number of columns of $J_0$, it is the maximal possible rank. In particular, $J_0$ is injective.

\subsection{Final Steps}
We can now finish off the proof of Nagata's Conjecture, in the form of Thm.~\ref{Nagata-proper-thm}:
By Sec.~\ref{square-ssec}, it holds for square numbers $r = k^2 \geq 16$. 

Lem.~\ref{inj-lem} shows that it holds for non-square numbers $r > 9$ if we can find a smooth plane cubic curve $B \subseteq \mathbb{P}^2_\mathbb{C}$ such that the linear map $J_B$ is injective. 

Choosing $B := E_\tau$ as in Sec.~\ref{theta-ssec} and letting $\tau$ tend to $0$, this follows from $J_0$ being injective, as implied by Thm.~\ref{J_0-inj-thm}.

\section{Open AI's Lean Formalization}

We now study the Lean formalization of Nagata's Conjecture and its proof as provided by Open AI. The relevant \lean{.lean}-files are all contained in the folder \lean{main/lean/OAI/AlgebraicGeometry/PlaneCurves} of Open AI's Github repository (see \cite{OpenAILeanNagata}) and only import modules among themselves or from Mathlib.

\subsection{Correspondence of Conjecture and Formalized Statement} \label{corr-ssec}

Nagata's Conjecture is formalized as the theorem \lean{Nagata.nagata_conjecture} in the file \lean{Nagata.lean}:

\resizebox{\textwidth}{!}
    {\includegraphics{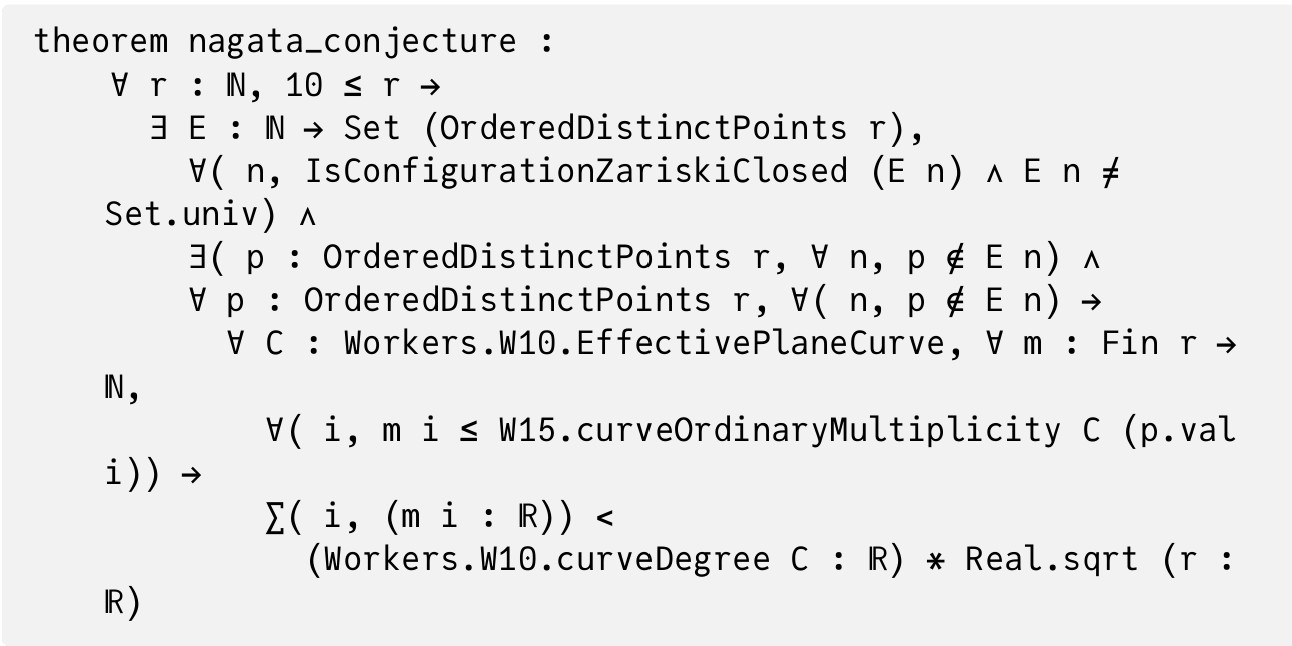}}

If we want to check whether this expression actually formalizes what we mean by Nagata's Conjecture, specifically: the Theorem on p.1, we must scrutinize its construction and ingredients.
\begin{itemize}
\item First of all, the logic of the statement is correct if we assume that the telling names of the involved objects keep their promise --- that must be verified next. Note that the existence of a very general point \lean{p} is automatic since we work over the uncountable field $\mathbb{C}$. But this information is hidden behind other notions.

\item \lean{OrderedDistinctPoints r} abbreviates injective maps from
\lean{Fin r} to \lean{PlanePoint}, the projectivization of the complex vector space $\mathbb{C}^3$, encoded as the \lean{Projectivization} of the maps from \lean{Fin 3} to $\mathbb{C}$ in \lean{Configuration.lean}.

This is a concept from Mathlib introduced in 
\begin{center} \lean{LinearAlgebra.Projectivization.Basic}, \end{center}
and the same file contains the proofs and constructions of elementary properties and objects that we expect from it, for example homogeneous coordinates of points. In other words, Mathlib immediately presents its API, and this is the true reason why we trust in Mathlib formalizations to represent notions given in natural language, not that Mathlib is written and curated by humans. In the end, we are convinced that  \lean{OrderedDistinctPoints r} formalizes $r$ distinct points in $\mathbb{P}^2_\mathbb{C}$.

\item \lean{IsConfigurationZariskiClosed} in \lean{Configuration.lean} checks whether a subset of $r$ distinct points (and not a subset of $(\mathbb{P}^2_\mathbb{C})^r$) consists of points whose homogeneous coordinates evaluate to $0$ in finitely many multihomogeneous polynomials. These are formalized as \lean{MultihomogeneousEquation}, a misleading term whose definition only allows for $r$ sets of $3$ variables. That certainly violates Mathlib's insistence on generalising notions as far as possible, and the definition also lacks an API. Nevertheless, the code is correct.

\item An \lean{EffectivePlaneCurve} is defined in \lean{EffectiveCurves.lean} as a non-empty finite collection of ideals in the ring \lean{TernaryPolynomial}~, an abbreviation for the polynomial ring $\mathbb{C}[X,Y,Z]$. Each ideal is prescribed to be non-zero, prime, principal and homogeneous; all of these notions are imported from the Mathlib. Thus, the formalization describes the plane algebraic curves in Nagata's Conjecture as a sort of effective cycle of irreducible curves (but not using Mathlib's notion of \lean{AlgebraicGeometry.AlgebraicCycle}), allowing for coefficients $> 1$ by repetition, but not providing a method to decide whether two such ``cycles" are equal. 

This is certainly not the way we prefer to think of the curves in Nagata's Conjecture; instead they should be seen as members of a linear system. But linear systems are not defined in Mathlib.
\item \lean{curveOrdinaryMultiplicity} in \lean{CycleMultiplicity.lean} calculates the multiplicity of \lean{C : EffectivePlaneCurve} in \lean{p : PlanePoint}, by first picking a homogeneous polynomial \lean{curveEquation C} with zero locus $C$, using the Axiom of Choice, then a standard affine chart containing \lean{p}~, using \lean{chart_exists} in \lean{Configuration.lean}, and finally calculating the multiplicitiy by using \lean{AffineMultiplicity.ordinaryMultiplicity} from the Taylor polynomial around \lean{p}.

This procedure relies on several other methods, including dehomogenization. Whereas the algorithm of \lean{dehomogenize} in \lean{Configuration.lean} is still simple enough to be checked by hand, some facts would further support this assessment, for example a description of the effects of first dehomogenizing and then homogenizing, and conversely. Trusting the calculation of multiplicities as a whole would come more easily if the independence of affine charts and coordinate systems, and its valuative properties were shown, together with a calculation of the multiplicity of a linear polynomial as $1$. But even without these proofs, the algorithm is certainly delivering the desired result.

\item The \lean{curveDegree} is also extracted from \lean{curveEquation}. However, it is quite confusing to follow the construction of the \lean{curveEquation} from an \lean{EffectivePlaneCurve}: After six steps, it finally relies on the Mathlib fact \lean{Ideal.associatesEquivIsPrincipal}, which states that principal ideals and ring elements up to scalar multiplication are equivalent. At least, in \lean{Factorization.lean} there is a converse of this construction, \lean{equationIdealCycle}, and the inverseness is proven. But all that in the end tells us that it would save a considerable amount of code to define an \lean{EffectivePlaneCurve} simply as a principal homogeneous ideal; the decomposition into its prime components is nowhere needed.  
\end{itemize}

\subsection{Comparing Formalized and Natural-Language Proof} \label{comp-ssec}
In the slop of Open AI's formalization it is often difficult to connect the code with the natural language proof. But in the end, if we do not let us get distracted too much by series of long-named but minimal variations, with long repetitive lists of parameters satisfying assumptions, and jumps between \lean{.lean} files, a close alignment between formalisation and manuscript emerges. It only breaks down at two places, for the same reason and with the same effect: Since Open AI does not want to build the code needed for line bundles, linear systems and cohomology on top of Mathlib, $\mathbb{P}^2_\mathbb{C}$ cannot be degenerated to the normal cone of smooth curves of genus $\geq 1$, but will be degenerated to the normal cone of a union of $\geq 3$ lines instead. But that deviation just simplifies calculations on the one hand and makes them less transparent on the other hand, and does not introduce a new idea.

We now describe the running of the formalization in more details. Note that since the code compiles we do not need to scrutinize the definitions introduced on the way as deeply as in Sec.~\ref{corr-ssec}. Theorems, lemmas and definitions are referred to by their full name, usually lengthy and non-telling, together with the \lean{.lean} file in which they appear, to ease searches. If no \lean{.lean} file is directly mentioned it will be the last one appearing before. Often, we omit a lot of incremental intermediate steps.  

The first step is a lengthy reformulation of Nagata's Conjecture to a version using homogeneous polynomials. Once again the introduction of  \lean{EffectivePlaneCurve} in the original statement only causes additional complications. The actual proof then starts with \lean{nagata_full} in \lean{Nagata.lean}.

The first basic case distinction, between a square and a non-square number $r$ of points in $\mathbb{P}^2_\mathbb{C}$, is already obscured behind a flurry of theorems given names with overlength, but still not telling: \lean{fullNagata_of_genuine_source_construction} deduces Nagata's Conjecture from the existence of a non-zero section $F$ in the kernel of $J_B$ (see Lem.~\ref{inj-lem}) if $r$ is not a square and $A_{r,d,m} = U_r$. Since the statement includes a lot of the parameters needed to construct $J_B$, it is difficult to read. \lean{CoefficientSpaces.source_fixed_scaled_construction} then constructs this section under the assumptions, using theta functions.

The proof of \lean{fullNagata_of_genuine_source_construction} applies
\lean{fullNagata_of_nonsquare_interior_exclusion} 
that shows Nagata's Conjecture under the assumption that $r$ not a square always implies $A_{r,d,m} \subsetneqq U_r$ if $d \leq \sqrt{r} m$. Its proof in \lean{FullTarget.lean} actually contains the case distinction of $r$ square or non-square, but all we need to do here in the non-square case is to reduce Nagata's Conjecture to Thm.~\ref{Nagata-proper-thm}. The actual work in the non-square case starts in \lean{cubic_low_degree} in \lean{CubicEquations.lean} establishing the lower bound $3m < d$ and \lean{genuine_source_geometric_contradiction}, which shows that a section $F$ as above cannot exist. We will discuss their proofs later.

In the square case, \lean{supportLocus} in \lean{UniversalReduction.lean} provides the exceptional loci $A_{d, \underline{m}}^{(r)}$ of Sec.~\ref{prelim-ssec}, whereas
\begin{center} \lean{square_strict_inequality_outside_supportExceptionalUnion} \end{center} 
in \lean{SquareReduction.lean} proves the degree-multiplicity inequality, by contradiction: If the inequality fails for arbitrary multiplicities, 
\begin{center} \lean{universalEqualSupport_of_violation} \end{center}
in \lean{UniversalReduction.lean} shows as in Sec.~\ref{prelim-ssec} that there are $d, m$ with $A_{k^2,d,m} \subsetneqq U_r$ and $d \leq km$, and this possibility is excluded by \lean{square_universalSupport_degree_gt}. Note that the ``homogenization" of the multiplicities is also reduced to \lean{universalEqualSupport_of_violation} in the non-square case, but in great and unnecessary length. 

The proof of \lean{square_universalSupport_degree_gt} deviates substantially from the proof of the square case in Sec.~\ref{square-ssec}, without introducing a new idea: Instead of degenerating to the normal cone of a smooth curve $B \subseteq \mathbb{P}^2_\mathbb{C}$ of degree $k$, the union of $k$ lines in $\mathbb{P}^2_\mathbb{C}$ with the maximal number of intersection points is used, constructed by \lean{homogeneousLineUnion} in \lean{LineRestriction.lean}. If $k = 4$, the lines are given in affine coordinates $x, y$ on the chart $\{Z \neq 0\}$ by
\[ y = 0,\ y = -x + 1,\ y = -2x + 1\ \mathrm{and\ } y = -3x + 9. \]

The advantage of this change is that all calculations can be performed explicitly without recurring to line bundles, linear systems and their cohomology. In particular, the non-torsion argument of Sec.~\ref{square-ssec} to choose $k^2$ sufficiently general points on the $k$ lines is not needed, and it follows directly from the limit process that sections on the union of $k$ lines are restrictions of homogeneous polynomials on $\mathbb{P}^2_\mathbb{C}$, without using the vanishing of a $H^1$-group. The disadvantage is that it is almost impossible to see how and why the arguments work if we do not interpret them as calculations on a degeneration to the normal cone of the union of $k$ lines.

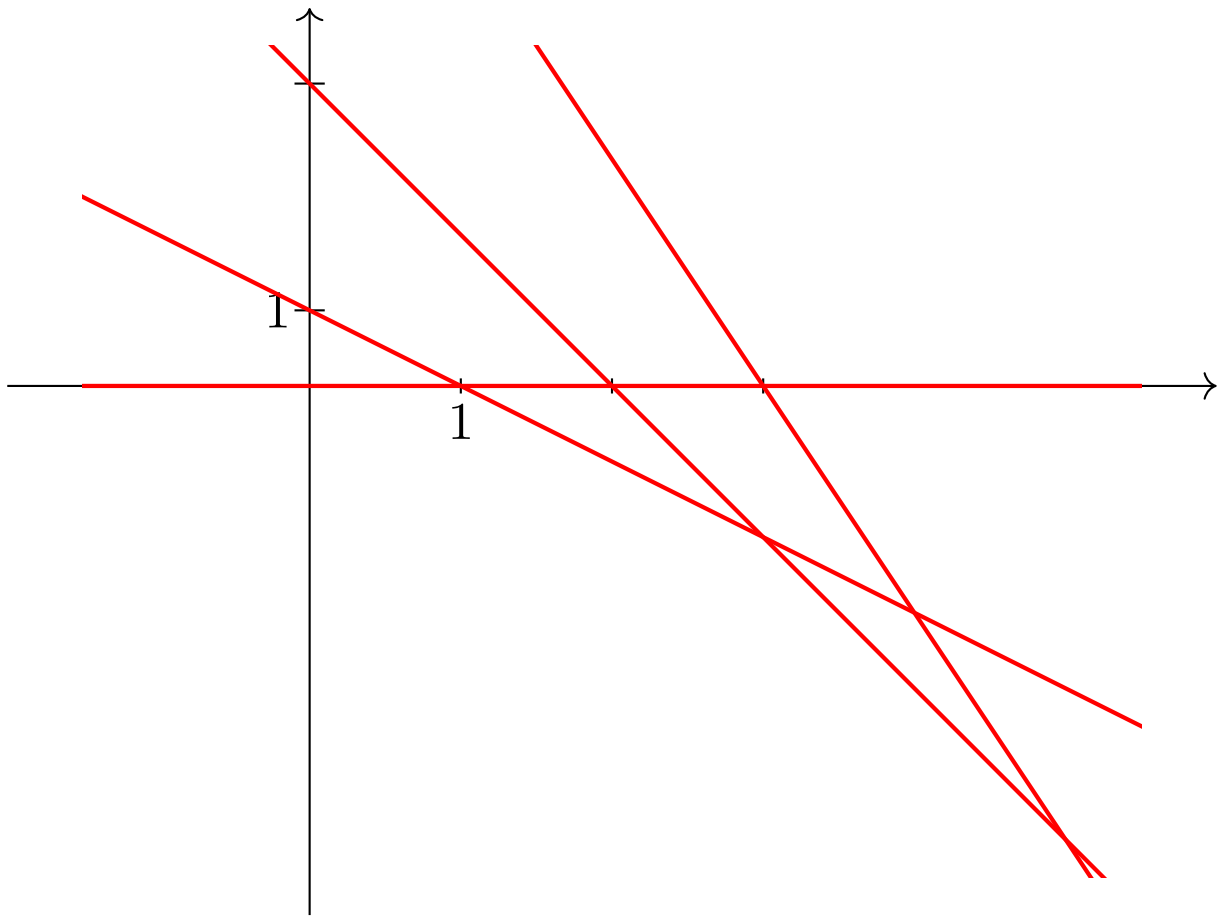
\begin{figure}
\begin{tikzpicture}[x=1cm,y=0.5cm] 

\draw[->] (-2,0) -- (6,0); 
\draw[->] (0,-7) -- (0,5); 

\foreach \x in {1,2,3} 
{ 
  \draw (\x,-0.1) -- (\x,0.1); 
} 
\node[below] at (1,0) {$1$}; 

\foreach \y in {1,4} 
{ 
  \draw (-0.1,\y) -- (0.1,\y); 
} 
\node[left] at (0,1) {$1$}; 

\begin{scope} 
\clip (-1.5,-6.5) rectangle (5.5,4.5); 

\draw[red,thick] (-2,0) -- (6,0); 
\draw[red,thick] (-2,3) -- (6,-5); 
\draw[red,thick] (-2,8) -- (6,-8); 
\draw[red,thick] (-2,15) -- (6,-9); 

\end{scope}  
\end{tikzpicture}

\caption{Union of $4$ lines used for degeneration to normal cone in formalization.}

\end{figure}

In the non-square case, the proof of $3m < d$ starting in \lean{cubic_low_degree} deviates in the same way as above from the proof in Sec.~\ref{3m-bound-ssec}, by using a triangle of lines instead of a smooth elliptic curve as the base of the normal cone to which $\mathbb{P}^2_\mathbb{C}$ is degenerated. 
 
The proof of 
\begin{center} \lean{genuine_source_geometric_contradiction} \end{center} 
in \lean{BasicNoncancellation.lean} leads after two steps to the degeneration to one fat point as in Sec.~\ref{deg-fat-ssec}, in \lean{source_actual_section_bridge_contradiction} that uses \lean{ActualSection} and \lean{actualJetMap} of \lean{SectionKernels.lean}. The degeneration is justified in \lean{actual_kernel_of_every_configuration}. 

\begin{center} \lean{source_coefficient_bridge_contradiction} \end{center}
in \lean{BasicNoncancellation.lean} states that $\ker J_\tau \neq 0$ is false (and not that $\ker J_\tau = 0$), as in Lem.~\ref{inj-lem}. After three more steps, 
\begin{center} \lean{eventually_injective_finite_jet_matrix} \end{center}
in \lean{JetGerms.lean} reduces this claim to $J_0$ injective, for $\tau$ sufficiently close to $0$, as in Sec.~\ref{nodal-deg-ssec}.

The calculation of the kernel of $J_0$ starts in \lean{B0_mulVec_injective} of \lean{ExponentMatrices.lean}, split up into \lean{interpolate_integer_finset} ($=$ Lem.~\ref{lattice-interpol-lem}) and \lean{finite_exponent_interpolation} ($=$ Thm.~\ref{J_0-inj-thm}), both in \lean{Rows.lean}. 

The error appearing in the proof of 
\cite[Lem.5.1]{OpenAI2026Nagata} (see Rem.~\ref{err-1-5-rem}) is corrected (six steps further down) in \lean{interpolate_ordered_rows} of \lean{Interpolation.lean}, by defining the univariately interpolating polynomial $P_i(Y)$ in the same way as in the proof of Lem.~\ref{lattice-interpol-lem}).

Note also that the interpolation in \lean{interpolate_integer_finset} is not necessarily 
on lattice points in $\mathbb{Z}^2 \subseteq \mathbb{C}^2$, but on more general points in $\mathbb{C}^2$ whose second coordinates are equal on specifically bounded numbers of points.


\printbibliography

\end{document}